\documentclass[10pt, reqno]{amsart}
\usepackage{enumitem}
\usepackage{a4wide}
\usepackage{amsmath,amssymb,amsfonts,amsthm}
\usepackage{accents}
\usepackage{xcolor}
\usepackage{esint}
\usepackage{tikz}
\usetikzlibrary{decorations.pathreplacing}
\usepackage{cancel}

\usepackage[colorlinks=true,urlcolor=blue,
citecolor=red,linkcolor=blue,linktocpage,pdfpagelabels,
bookmarksnumbered,bookmarksopen]{hyperref}

\theoremstyle{plain}

\newtheorem{theorem}{Theorem}[section]
\newtheorem{lemma}[theorem]{Lemma}
\newtheorem{proposition}[theorem]{Proposition}

\newtheorem{remark}[theorem]{Remark}
\theoremstyle{definition}

\theoremstyle{definition}
\numberwithin{equation}{section}

\def\R{\mathbb{R}}

\def\Z{\mathbb{Z}}
\def\N{\mathbb{N}}

\def\H{\mathcal{H}}
\def\D{\mathcal{D}}
\def\T{\mathbb{T}}
\def\P{P_{\T^3}}

\def\vphi{\varphi}
\renewcommand{\div}{\mathrm{div}}

\newcommand{\wto}{\rightharpoonup}

\newcommand{\eps}{\varepsilon}
\renewcommand{\H}{\mathcal H}

\newcommand{\pa}{\partial}

\newcommand{\medint}{-\kern -,375cm\int}
\newcommand{\medintinrigo}{-\kern -,315cm\int}

\def\beq{\begin{equation}}
\def\eeq{\end{equation}}

\title[Consistency and asymptotic regularity]{Consistency and asymptotic regularity for the Mullins-Sekerka flat flow in 3D}

 \author{Nicola Fusco} \address{Dipartimento di Matematica e Applicazioni, Universit\`a di Napoli Federico II, Italy}\email{n.fusco@unina.it}
\author{Vesa Julin}\address{Matematiikan ja Tilastotieteen Laitos, Jyv\"askyl\"an Yliopisto, Finland}\email{vesa.julin@jyu.fi}

\author{Massimiliano Morini}\address{Dipartimento di Scienze Matematiche Fisiche e Informatiche, Universit\`a di Parma, Italy}\email{massimiliano.morini@unipr.it}

\begin{document}
\maketitle
\begin{abstract} 
We prove a new short-time regularity estimate for the minimizing-movement scheme for the three-dimensional Mullins-Sekerka flow. 
Suppose the initial interface is an $H^{5/2}$ normal graph over a smooth reference surface and its height is sufficiently small in $C^1$. Then the discrete height functions remain uniformly bounded in $H^{5/2}$ on a time interval independent of the time step. This gives a direct proof of weak-strong uniqueness of the flat flow, which was recently obtained  in \cite{FHLS} using entropy methods. We also prove asymptotic regularity of the flow which upgrades the $L^1$-convergence to the ball obtained in \cite{JMOS} to smooth exponential convergence. In particular,  if the initial set has small mass and the flat flow does not produce bubbling, then the flow eventually becomes smooth. 
\end{abstract}

\section{Introduction}
We study the Mullins-Sekerka equation on the three-dimensional flat torus  of side length $R$,  $\T_R^3:=\R^3/(R\Z)^3$. A family of sets $(E_t)_{t \in [0,T)}$ is a classical solution of the Mullins-Sekerka equation starting from $E_0$ if there is a family of diffeomorphisms $\Phi_t: \T_R^3 \to \T_R^3$ with $\Phi_0 = id$ and $\Phi_t(E_0) = E_t$, and if the evolution satisfies
\begin{equation}
\label{eq:mullins}
\begin{cases}
&V_t = [\pa_\nu U_t] \quad \text{on } \, \pa E_t \\
&U_t = H_{E_t} \quad \text{on } \, \pa E_t\\
&\Delta U_t = 0  \quad \text{in } \, \T_R^3  \setminus \pa E_t.
\end{cases}
\end{equation}
Above $V_t$ is the normal velocity,  $[\pa_\nu U_t]$ denotes the jump of the exterior normal derivative of the potential $U_t$ across $\pa E_t$, that is $[\pa_\nu U_t]=\pa_\nu U_t^+-\pa_\nu U_t^-$, where $U_t^+$ and $U_t^-$ denote the  restrictions of $U_t$ to $\T_R^3\setminus \bar E_t$ and to $E_t$, respectively, and $\nu$ denotes the exterior normal to $\pa E_t$.
The mean curvature   $H_E$ is the sum of the principal curvatures of $\pa E$.

The equation was introduced by Mullins and Sekerka in \cite{MS} to model phase transformations and crystal growth during solidification or precipitation. 
Pego \cite{Pego}  formally derived the flow as the sharp-interface limit of the Cahn-Hilliard equation and later  Alikakos, Bates and Chen \cite{AlBaCh} rigorously proved this convergence.
For regular initial data the equation  \eqref{eq:mullins} has a unique smooth solution for a short time, which follows  by adapting the result in $\R^n$ from  \cite{ES1} to the periodic setting (see \cite[Theorem 3.3]{AFJM}). In  \cite{ES2} Escher and Simonett  prove that the ball is dynamically stable, i.e.,  if the initial set is close to the ball,  the classical solution  exists globally in time  and converges smoothly to a translate of the ball. Recall that in the flat torus there are several stable critical points and it is proven by the authors \cite{AFJM}  that strictly stable critical sets are dynamically stable under the periodic flow.

Classical solutions can develop finite-time singularities, for example through the disappearance of a component  \cite{AF}. The minimizing-movement scheme of Luckhaus and Sturzenhecker \cite{LS}  gives  globally defined flat flows that are continuous in $L^1$, see Section~\ref{submms}. R\"oger \cite{Ro}, building on Sch\"atzle  \cite{Sch}, used varifolds to formulate the Gibbs-Thomson law for weak solutions including flat flow solutions. Hensel and Stinson \cite{HS} constructed De Giorgi-type varifold solutions satisfying a sharp energy-dissipation inequality and proved that any flat flow is a solution in this sense. Fischer, Hensel, Laux and Simon \cite{FHLS} proved weak-strong uniqueness in this class on bounded domains in dimensions two and three by a relative-entropy argument.

In this article we study directly the discrete approximation scheme from \cite{LS} and provide a new regularity estimate in Theorem  \ref{convergence}, which  gives a time interval on which  the discrete interfaces remain normal graphs with $H^{5/2}$-bounds uniform in the time step. 
The estimate requires only that the initial interface is a $C^1$-small normal
graph over a smooth reference surface, with mean curvature bounded in
$H^{1/2}$. The key observation is that, as long as these bounds hold, the
Dirichlet energy of the potential can increase by at most a constant multiple
of the time step at each step of the scheme, see Proposition~\ref{mainestimate}. This is a discrete counterpart of
the differential inequality satisfied by the Dirichlet energy of the potential
along smooth solutions. Since the potential coincides with the mean curvature
on the interface, up to a Lagrange multiplier, this yields the uniform
$H^{5/2}$-bound. A crucial role in obtaining the bounds  is played by the $\Lambda$-minimality property established  in Lemma~\ref{lm:vesa} via a careful calibration argument. 

We then use these estimats to compare the flat flow with the classical solution and obtain a direct proof of weak-strong uniqueness for flat flows of \eqref{eq:mullins}.

\begin{theorem}\label{consistency}
Let  $F_0 \subset \T_R^3$ be a smooth set. If  $T>0$ is the maximal existence time of the classical Mullins-Sekerka flow $F_t$ starting from $F_0$, then every flat flow $E_t$ starting from $F_0$ coincides with the classical solution, i.e.,  $E_t=F_t$ for all $t\in[0,T)$.

The same conclusion holds for nearby $C^{2,\alpha}$ initial sets.  Given $\alpha \in(\tfrac12,1)$ and $M\geq 1$, there exists $\sigma_0>0$ such that    if  $E_0$ is $C^1$-close to $F_0$ in the sense that 
\[
\partial E_0 = \{ x+ \psi_0(x) \nu_{F_0}(x) : x \in \partial F_0 \},
\]
with $\|\psi_0\|_{C^{2,\alpha}(\partial F_0)}  \leq M$ and  $\|\psi_0\|_{C^1(\pa F_0)} \leq \sigma_0$, then  every flat flow $E_t$ starting from $E_0$ coincides with the classical solution $F_t$ starting from $E_0$ as long as the latter exists. 
\end{theorem}
Theorem \ref{consistency} differs from the main result in \cite{FHLS} as we do not prove that the flat flow is a varifold-type solution  of \eqref{eq:mullins}. Instead, in Theorem~\ref{convergence}
we obtain a ``strong''  evolution law on the interval of $H^{5/2}$ regularity, compare the resulting solution with the classical flow, and restart the scheme along the classical evolution. Related consistency arguments for volume-preserving mean curvature flow and surface diffusion appear in \cite{JN} and  \cite{CFJK}. The difference from these earlier works is that here the $H^{\frac52}$-regularity is more natural as the dissipation inequality implies   $H^{\frac52}$-bounds  integrated in time. This enables us to prove the second main result which is the asymptotic regularity of the flow. This is the reason for the somewhat technical $C^{2,\alpha}$-stability statement in Theorem \ref{consistency}. 
 
By \cite{JMOS}, the flow approaches in  $L^1$ to a union of balls of equal size. In the single-ball case,  we upgrade this convergence from $L^1$ to smooth convergence. 
 The perimeter condition below forces the limit to be a single ball, since $4\pi\,2^{1/3}r^2$ is the total perimeter of two equal balls of volume $1/2$ each. We expect the union of  several balls not to occur generically as a long-time limit since they form  an unstable configuration. 

\begin{theorem}\label{asymptotics}
For every $M>0$ there exists $R_0=R_0(M)>0$ with the following property. Let $R\geq R_0$ and let $(E_t)_{t\geq0}$ be a flat flow solution to the Mullins-Sekerka flow in $\T_R^3$, starting from a set of finite perimeter $E_0\subset\T_R^3$ with $|E_0|=1$ and $P_{\T_R^3}(E_0)\leq M$. Denote by $r=(3/(4\pi))^{1/3}$ the radius of the ball of volume $1$, and assume
\[
\liminf_{t\to\infty}P_{\T_R^3}(E_t)<4\pi\,\sqrt[3]{2}\,r^2.
\]
Then there is $T>0$ such that the flat flow is a smooth classical solution to the Mullins-Sekerka flow in $[T,\infty)$ and converges to a ball $B_r(x_0)$, for some $x_0\in\T_R^3$, exponentially fast in every $C^k$ norm. To be more precise,  there is a family of functions $\psi(\cdot,t):\partial B_r(x_0)\to\R$ such that for all $t\geq T$ we may write
\[
\partial E_t=\{x+\psi(x,t)\nu_{B_r(x_0)}(x):x\in\partial B_r(x_0)\},
\qquad
\|\psi(\cdot,t)\|_{C^k(\partial B_r(x_0))}\leq C_k e^{-c_k t},
\]
for every integer $k\geq0$, with constants $C_k,c_k>0$.

\end{theorem}
A simple corollary then states that  for any initial set $E_0$ with $|E_0| =1$  and $P(E_0) < 4\pi\,\sqrt[3]{2}\,r^2$, which is not diffeomorphic to the ball, the flat flow develops a singularity.  
A similar asymptotic result was obtained in \cite{OSW}, where the authors prove the asymptotic convergence to the half-space under an additional hypothesis that 
the  evolution is smooth  once the interface becomes a Lipschitz graph with sufficiently small slope.  The proof of Theorem \ref{asymptotics}  is more straightforward than the proof of the corresponding result on asymptotic regularity for the volume-preserving mean curvature flow \cite{AJJ}. This follows from Theorem  \ref{convergence} and from the fact that \eqref{eq:mullins} is  of higher order and thus has a stronger dissipation estimate.  We also discuss the case when the limit is a multi-bubble configuration: if the limiting balls stay well separated for large times, the
conclusion of Theorem~\ref{asymptotics} still holds; that is,  the flat flow eventually becomes smooth
and converges exponentially fast to the union of balls in every $C^k$ norm,
see Remark~\ref{palledisgiunte}.

\section{Notation and preliminary results}

\subsection{Notation}

By scaling  we may assume that the torus has side length one and denote simply $\T_1^3 =  \T^3$. 

We use  the same notation as in  \cite{JuMoPoSpa} and  \cite{CFJK}, with a few differences due to the fact that here we do not need notation from Riemannian geometry. We are working in the flat torus $\T^3$, which is  the quotient of  $\R^3$  with respect to 
 the equivalence relation $x\sim y \iff x-y\in \Z^3$. All function spaces  $W^{k,p}(\T^3)$ (the Sobolev space), $H^s(\T^3)$ (the fractional Hilbert space) and  $C^{k,\alpha}(\T^3)$ (the H\"older space) for  $k\in \N$, $\alpha \in (0,1)$, $s >0$  and $p\geq 1$, can be identified with the corresponding spaces of $\mathbb Z^3$-periodic functions on $\R^3$.
We denote the differential or gradient in the Euclidean space by $\nabla$, the divergence by  $\text{div}$ and the Laplacian by $\Delta$. The inner product between vectors $x$ and $y $ is denoted by $x \cdot y$, but we also use the notation $\langle x, y \rangle$ when it is more convenient.    

We denote the Lebesgue measure of a set $E \subset \T^3$ by $|E|$.    In the periodic setting, the (relative) perimeter of a set $E\subset\T^3$ is defined as
 \[
 P_{\T^3}(E):=\sup\biggl\{\int_E \text{div} \vphi\, dz:\, \vphi\in C^1(\T^3; \R^3)\,, \|\vphi\|_\infty \leq 1 \biggr\}\,.
 \]

We will mostly deal with regular  sets $E \subset \T^3$.  As usual, a set $E \subset \T^3$ is said to be $C^{k,\alpha}$-regular, for some integer $k\geq1$ and an exponent $ 0<\alpha\leq1$, if its boundary is a $C^{k,\alpha}$-regular hypersurface. 
We denote the outer unit normal by $\nu_E$. 

 For a given map  $X \in C^1(\T^3;\R^m)$ we define its tangential differential on $\pa E$ as
a matrix-valued function $\nabla_{\pa E} X : \pa E \rightarrow \R^m \otimes \R^3$ by setting
\[
\nabla_{\pa E} X := \nabla X - (\nabla X   \nu_E) \otimes  \nu_E
\]
and, by a slight abuse of notation,  the tangential gradient   of a real-valued function $u : \T^3 \to \R$ by $\nabla_{\pa E} u = \nabla u -  (\nabla u \cdot \nu_E) \, \nu_E$. 
In the case $m=3$, the tangential divergence of $X$  is defined as $\div_{\pa E} X := \text{Tr}(\nabla_{\pa E} X)$.  The tangential differential $\nabla_{\pa E} X$ depends only on the values of $X$ on the boundary $\partial E$. We may therefore define $\nabla_{\pa E} X $ for any $X \in C^1(\partial E;\R^m)$ by extending $X$ to $\T^3$.   If $E$ is $C^2$-regular, we define the symmetric matrix associated with the  second fundamental form as  $B_E = \nabla_{\pa E} \nu_E$, which differs from the standard  definition  as here $B_E$ is a $3\times 3$-matrix with $\nu_E$ in its kernel.   The mean curvature can then be written as $H_E= \text{Tr}(B_E) = \div_{\pa E} \nu_E$ and the divergence theorem  for  $X \in C^1(\pa E ;\R^3)$  states  
\[
\int_{\pa E} \div_{\pa E} X \, d \H^2 = \int_{\pa E} H_E (X \cdot \nu_E) \, d \H^2.
\]
If the above holds for a $C^1$-regular set $E$ for some $H_E \in L^1(\pa E)$, then we say that $H_E$ is the distributional mean curvature of $E$.  Finally, we define the Laplace-Beltrami  operator for a given function  $u \in C^2(\pa E)$ as 
\[
\Delta_{\pa E} u := \div_{\pa E}(\nabla_{\pa E} u).  
\]

\subsection{Preliminaries}
In the following we denote by $F_0$ a smooth reference set in $\T^3$ and by $\sigma$ a positive number such that the orthogonal projection map is smooth in the tubular neighborhood $\mathcal N_\sigma(\pa F_0)$ of $\pa F_0$ of width $\sigma$ and $F_0\cup\mathcal N_\sigma(\pa F_0)\neq \T^3$. For   $\sigma>0$ we define the family of open sets
\begin{multline}\label{cfrak}
\mathfrak C^1_\sigma(F_0):=\{E\subset\T^3:\,{\rm dist}(x,F_0)<\sigma \,\,\forall x\in E,\cr
 \pa E=\{x+\psi(x)\nu_{F_0}(x): x\in\pa F_0\},\, \text{with}\, \|\psi\|_{C^1(\pa F_0)}<\sigma\},
\end{multline}
where $\nu_{F_0}$ is the exterior normal to $F_0$. We warn the reader that whenever we say that a constant depends on $F_0$ we actually mean that it depends on the regularity  of $\pa F_0$. 

We define the Sobolev spaces $H^s(\partial F_0)$ for $s \geq 0$ and   $W^{k,p}(\partial F_0)$ for $k =0,1,2,\dots$ and $p \in [1,\infty]$  as in  \cite{Tri}, with the convention that  $H^k(\partial F_0) = W^{k,2}(\partial F_0)$ for nonnegative integers  $k$.  For a short introduction we also refer  to \cite{Tay1}. 
We recall that for the definition we choose a finite smooth atlas
\[
\psi_j:U_j \to \partial F_0 , \qquad j=1,\ldots,N,
\]
and a smooth partition of unity $\{\zeta_j\}_{j=1}^N$, with $\text{supp} \, \zeta_j\subset\! \subset   \psi_j(U_j)$.  Then for any regular function $u : \partial F_0 \to \R$ we define  $u_j=(\zeta_j u)\circ \psi_j$ and  extend $u_j$ by zero to $\R^2$. The fractional Hilbert norm is then defined as
\begin{equation} \label{def:manifold-norm}
\|u\|_{H^s(\partial F_0)}^2 := \sum_{j=1}^N \|u_j\|_{H^s(\R^2)}^2  = \sum_{j=1}^N \|(\zeta_j u)\circ \psi_j \|_{H^s(\R^2)}^2 
\end{equation}
and the norms $\|u\|_{W^{k,p}(\partial F_0)}$ and $\|u\|_{C^{k,\alpha}(\partial F_0)}$ are defined similarly. 

In this way all the standard interpolation inequalities are inherited from Euclidean space. In particular, we have the following result  (see  \cite[Theorem~1, part~A]{BrezisMironescu}). 
\begin{proposition}
\label{prop:interpolation}
For numbers $s_1>0$, $p_1, p_2 \in [1,\infty)$ and $\theta \in (0,1)$ let 
\[
s = \theta s_1 \qquad \text{and} \qquad  \frac{1}{p} = \frac{\theta}{p_1} + \frac{1-\theta}{p_2}.
\]
Then for every   $f \in W^{s_1,p_1}\cap L^{p_2}(\partial F_0; \R^m)$ it holds 
\[
\| f\|_{W^{s,p}(\partial F_0)} \leq C \| f\|_{W^{s_1,p_1}(\partial F_0)}^\theta \| f\|_{L^{p_2}(\partial F_0)}^{1-\theta}.
\]

\end{proposition} 
We will also take for granted the Sobolev embedding theorems and such facts as $\|\nabla_{\pa F_0} u\|_{H^s(\pa F_0)} \leq C \| u\|_{H^{s+1}(\pa F_0)} $ for $s \geq 0$.

If  $E \in \mathfrak{C}_{\sigma_0}^1(F_0)$, we may define the norms $W^{1,p}$  and $H^s$ for $s \in (0,1)$ by  
\[
\|f\|_{W^{1,p}(\pa E)} := \|f(x +\psi_E(x)\nu_{F_0})\|_{W^{1,p}(\pa F_0)} \quad \text{and } \quad  \|f\|_{H^s(\pa E)} := \|f(x +\psi_E(x)\nu_{F_0})\|_{H^s(\pa F_0)}. 
\] 
We may of course define an equivalent norm on $W^{1,p}(\pa E)$ using the more standard notation, i.e., 
\[
\| f\|_{W^{1,p}(\partial E)}^p \simeq   \int_{\partial E} |\nabla_{\partial E} f|^p + |f|^p\, d \H^2
\]
and  $\| f\|_{W^{1,\infty}(\partial E)} \simeq  \text{ess}\sup_{x \in \partial E} ( |\nabla_{\partial E}f| + |f|)$, where $a \simeq b$ means that there is a constant $C$ such that $\frac{1}{C} a \leq b \leq C a$.  The $H^s(\pa E)$-norm for $s \in (0,1)$ is equivalent to the norm defined via the Gagliardo seminorm 
\[
 \|f\|_{H^s(\pa E)}^2 \simeq \int_{\pa E}\int_{\pa E}\frac{|f(x)-f(y)|^2}{|x-y|^{2+2s}}\,d\H^2(x)  d \H^2(y) + \|f\|_{L^2(\pa E)}^2.
\]  
We note also  that the $H^{\frac12}(\pa E)$-norm  is equivalent to the $H^1(\T^3)$-norm of the harmonic extension $\tilde f$ of $f$ to $\T^3 \setminus \partial E$. This can be shown, for instance,  using the Trace Theorem and the fact that the trace operator has a continuous right inverse, see \cite[Theorem~1.5.1.3]{G}. Moreover, the continuity constants of both operators are uniform in the class  $\mathfrak C^1_{\sigma_0}(F_0)$. Therefore, 
one can in fact show that there exists a constant $C>1$ depending only on $F_0$ and $\sigma_0$ such that
$$
\frac{1}{C}\|\tilde f\|_{H^1(\T^3)}\leq\|f\|_{H^{\frac12}(\pa E)}\leq C \|\tilde f\|_{H^1(\T^3)} 
$$
for all $E\in \mathfrak C^1_{\sigma_0}(F_0)$ and for all $f\in H^{\frac12}(\pa E)$. 

The $H^{-s}(\partial F_0)$-norm  is defined by duality 
\[
\|f\|_{H^{-s}(\pa F_0)} :=\sup_{\|g\|_{H^s(\pa F_0)} \leq 1} \int_{\pa F_0} g f \, d\H^2.
\]  
Since $\pa F_0$ is smooth, this is equivalent to the definition in \cite{Tri}.  For  $E \in  \mathfrak{C}_{\sigma_0}^1(F_0)$ we define the norm $\|f\|_{H^{-s}(\pa E)}$ for $s \in (0,1]$ by duality. 
We  then trivially have
\begin{equation}
\label{eq:trivial-interpolation} 
\|f\|_{L^2(\pa E)}^2 \leq  \|f\|_{H^{\frac12}(\pa E)}\|f\|_{H^{-\frac12}(\pa E)}.
\end{equation}
We also have the following interpolation inequality on $\pa E$. For $s\in[0,1)$ it holds
\begin{equation}
\label{eq:non-trivial-interpolation1} 
\|f\|_{H^s(\pa E)} \leq  C\|f\|_{H^1(\pa E)}^{\frac{2s+1}{3}} \|f\|_{H^{-\frac12}(\pa E)}^{\frac{2-2s}{3}}
\end{equation}
where the constant of course depends on $F_0$ and $\sigma_0$. To prove this inequality, for $0<s<1$ we apply Proposition~\ref{prop:interpolation} with $s_1=1$ and $p_1=p_2=2$ to the function $x\mapsto f(x+\psi_E(x)\nu_{F_0}(x))$ on the fixed surface $\pa F_0$. By the definition of the positive Sobolev norms on $\pa E$, we obtain
\beq\label{aho}
\|f\|_{H^s(\pa E)} \leq C\|f\|_{H^1(\pa E)}^s\|f\|_{L^2(\pa E)}^{1-s}.
\eeq
 Taking $s=\frac12$ and using \eqref{eq:trivial-interpolation}, we get
\[
\|f\|_{L^2(\pa E)}^2 \leq \|f\|_{H^{-\frac12}(\pa E)}\|f\|_{H^{\frac12}(\pa E)} \leq C\|f\|_{H^{-\frac12}(\pa E)}\|f\|_{L^2(\pa E)}^{\frac12}\|f\|_{H^1(\pa E)}^{\frac12}.
\]
Hence
\beq\label{aho2}
\|f\|_{L^2(\pa E)} \leq C\|f\|_{H^1(\pa E)}^{\frac13}\|f\|_{H^{-\frac12}(\pa E)}^{\frac23}.
\eeq
In turn, combining \eqref{aho} and \eqref{aho2}, we obtain
\[
\begin{aligned}
\|f\|_{H^s(\pa E)} &\leq C\|f\|_{H^1(\pa E)}^s\|f\|_{L^2(\pa E)}^{1-s}
\leq C\|f\|_{H^1(\pa E)}^s\left(\|f\|_{H^1(\pa E)}^{\frac13}\|f\|_{H^{-\frac12}(\pa E)}^{\frac23}\right)^{1-s}\\
&=C\|f\|_{H^1(\pa E)}^{s+\frac{1-s}{3}}\|f\|_{H^{-\frac12}(\pa E)}^{\frac{2(1-s)}{3}}
=C\|f\|_{H^1(\pa E)}^{\frac{2s+1}{3}}\|f\|_{H^{-\frac12}(\pa E)}^{\frac{2-2s}{3}}.
\end{aligned}
\]
This concludes the  proof of \eqref{eq:non-trivial-interpolation1}.

 For $p \in [2,\infty)$, using the Sobolev embedding $\|f\|_{L^p(\partial E)} \leq C\|f\|_{H^s(\partial E)}$  for $s =1 - \frac{2}{p}$ and \eqref{eq:non-trivial-interpolation1}  yields 
\begin{equation}
\label{eq:non-trivial-interpolation2} 
\|f\|_{L^p(\pa E)} \leq  C\|f\|_{H^1(\pa E)}^{1- \frac{4}{3p}} \|f\|_{H^{-\frac12}(\pa E)}^{\frac{4}{3p}}.
\end{equation}

We define the norm $\|u\|_{H^s(F_0)}$  as in $\R^3$ using the extension operator, which is well-defined since $F_0$ is smooth (see \cite{Tay1}). If the set   $E \in \mathfrak{C}_{\sigma_0}^1(F_0)$ is such that $\|\psi_E\|_{C^k(\partial F_0)} \leq C$ then there is a $C^k$-regular diffeomorphism $\Phi : \T^3 \to \T^3$ such that $\Phi(F_0) = E$. We may therefore define the norm $\|u\|_{H^s(E)} := \|u \circ \Phi \|_{H^s(F_0)} $ for all $0 \leq s \leq k$. We will use this fact throughout the paper without further mention. We define the norms on the boundary similarly, i.e.,   $\|u\|_{H^s(\partial E)} := \|u \circ \Phi \|_{H^s(\partial F_0)} $ for all $0 \leq s \leq k$.

We will use the following lemmas. For the first, see \cite[Lemma~5.2]{AFJM}.
\begin{lemma}\label{lemmaduedue}
Assume that $\sigma_0>0$ is sufficiently small, depending only on $F_0$. Let $E\in \mathfrak C^1_{\sigma_0}(F_0)$,  with mean curvature $H_E\in H^{\frac12}(\pa E)$. Then $\psi_E\in H^{\frac52}(\pa F_0)$ and
$$
\|\psi_E\|_{H^{\frac52}(\pa F_0)}\leq C\big(1+\|H_E\|_{H^{\frac12}(\pa E)}^2\big),
$$
for some constant $C$ depending only on $F_0,\sigma_0$. In particular, $\psi_E \in C^{1,\frac12}(\pa F_0)$.
\end{lemma}
The above statement is slightly stronger than the statement of \cite[Lemma~5.2]{AFJM}, since here we assume merely $C^1$-regularity of the boundary $\partial E$ and not $C^{1,\alpha}$, but the same proof yields the claimed estimate.
The final conclusion $\psi_E \in C^{1,\frac12}(\pa F_0)$  is not explicitly stated in  \cite[Lemma~5.2]{AFJM} but  follows from Sobolev embedding. 

We will need the following product estimates. 
\begin{lemma}[Product estimates]\label{lem:products}
Let $\frac34 < s<1$,  $1< r <2$ and $\frac12 < \beta \leq 1$. 
Then, for $f,g: \partial F_0 \to\mathbb{R}$, the following estimates hold:
\begin{itemize}
\item[(i)] \qquad
   $ \|fg\|_{H^r(\partial F_0)} \leq C_r\|f\|_{H^r(\partial F_0)} \|g\|_{H^r(\partial F_0)}$, 
    \item[(ii)] \qquad
   $ \|fg\|_{H^{1/2}(\partial F_0)} \leq C_s\|f\|_{H^s(\partial F_0)} \|g\|_{H^s(\partial F_0)}$, 
     \item[(iii)]  \qquad   
$ \|fg\|_{H^{1/2}(\partial F_0)} \leq     C_r\|f\|_{H^r(\partial F_0)} \|g\|_{H^{1/2}(\partial F_0)}$,
 \item[(iv)]  \qquad   
$ \|fg\|_{H^{1/2}(\partial F_0)} \leq     C\|f\|_{C^{\beta}(\partial F_0)} \|g\|_{H^{1/2}(\partial F_0)}$,
 \item[(v)]  \qquad  If $\Phi : \pa E \to \pa F_0$ is a bi-Lipschitz map, then 
\[
 \|f\circ \Phi \|_{H^{1/2}(\partial E)} \leq C \|f \|_{H^{1/2}(\partial F_0)}.
\]
\end{itemize}
The constants depend  on  $s,r, \beta, F_0,\sigma_0$ and in (v) on the bi-Lipschitz constant of $\Phi$.
\end{lemma}

\begin{proof}
The inequalities (i)-(iii) follow from the corresponding inequalities in $\R^2$ (see  \cite[Theorem 7.4]{BH}). The inequality (iv) follows by using the Gagliardo seminorm as follows. We may write 
\[
\begin{split}
&\int_{\pa F_0}\int_{\pa F_0}\frac{|(fg)(x)-(fg)(y)|^2}{|x-y|^3}\,d\H^2(y)  d \H^2(x)\\ 
&\leq 2 \int_{\pa F_0} g^2(x)\int_{\pa F_0}\frac{|f(x)-f(y)|^2}{|x-y|^3}\,d\H^2(y)  d \H^2(x) +2 \int_{\pa F_0} f^2(x) \int_{\pa F_0}\frac{|g(x)-g(y)|^2}{|x-y|^3}\,d\H^2(y)  d \H^2(x)\\
&\leq C\|f\|_{C^\beta}^2 \int_{\pa F_0} g^2(x) \int_{\pa F_0}\frac{1}{|x-y|^{3-2\beta}}\,d\H^2(y)  d \H^2(x) + C\|f\|_{L^\infty}^2 \|g\|_{H^{\frac12}(\partial F_0)}^2.
\end{split}
\]
The claim then follows from $\int_{\pa F_0}\frac{1}{|x-y|^{3-2\beta}}\,d\H^2(y)  \leq C$. 
\smallskip

 The proof of (v) is also standard. We again rely on the  Gagliardo seminorm.  We then  have by the fact that $\Phi$ is bi-Lipschitz and by change of variables
\[
\begin{split}
\int_{\pa E}\int_{\pa E}\frac{|f(\Phi(x))-f(\Phi(y))|^2}{|x-y|^3}\,d\H^2(y)  d \H^2(x) &\leq C \int_{\pa E}\int_{\pa E}\frac{|f(\Phi(x))-f(\Phi(y))|^2}{|\Phi(x)-\Phi(y)|^3}\,d\H^2(y)  d \H^2(x) \\ 
&\leq C \int_{\pa F_0}\int_{\pa F_0}\frac{|f(z)-f(w)|^2}{|z-w|^3}\,d\H^2(z)  d \H^2(w). 
\end{split}
\]
This implies the claim.

\end{proof}

\begin{lemma}\label{H-12}
Let $E\in \mathfrak C^1_{\sigma_0}(F_0)$ with mean curvature $H_E\in H^{\frac12}(\pa E)$. Then for any $u\in H^{\frac12}(\pa E)$
$$
\| \nabla_{\pa E} u \|_{H^{-\frac12}(\partial E)} \leq C \| u \|_{H^{\frac12}(\pa E)}, 
$$
where $C$ depends only on $F_0,\sigma_0$ and on the $H^{\frac12}$-norm of $H_E$.
\end{lemma}
\begin{proof}
Let us first prove   that 
\begin{equation}\label{eq:lemma2.3-1}
\| \nabla_{\pa F_0} v \|_{H^{-\frac12}(\partial F_0)} \leq C \| v \|_{H^{\frac12}(\pa F_0)}. 
\end{equation}
We prove \eqref{eq:lemma2.3-1}  using the chart definition of the $H^{-\frac12}$-norm as in \cite{Tri}. As we mentioned, this is equivalent to the definition via duality.   Let $\zeta_j, U_j$ and the chart $\psi_j$ be as in the definition \eqref{def:manifold-norm} and denote $v_j = (\zeta_j v) \circ \psi_j $. Then it holds for $x \in U_j$ that  $\nabla_{\pa F_0} v(\psi_j(x))  = A_j(x) \nabla ( v \circ \psi_j) (x)$ for a smooth matrix field $A_j(\cdot)$.  Then we have 
\[
\|(\zeta_j \nabla_{\pa F_0}  v) \circ \psi_j\|_{H^{-\frac{1}{2}}(U_j) } \leq C\big(\|A_j(\cdot) \nabla v_j \|_{H^{-\frac{1}{2}}(U_j) } + \|v\|_{L^2(\pa F_0)}\big) \leq C \big(\| \nabla v_j \|_{H^{-\frac{1}{2}}(\R^2) } + \|v\|_{L^2(\pa F_0)}\big). 
\]
Using the Fourier transform it is immediate that 
\[
 \| \nabla v_j \|_{H^{-\frac{1}{2}}(\R^2) } \leq  \| v_j \|_{H^{\frac{1}{2}}(\R^2) }. 
\]  
The inequality \eqref{eq:lemma2.3-1} then follows from the definition \eqref{def:manifold-norm}. 

Let us then prove the claim. For $u: \pa E \to \R$ we define  $v: \pa F_0 \to \R $ as $v(x) = u(x + \psi_E(x)\nu_{F_0}(x) )$.  We use the dual characterization of the $H^{-\frac12}$-norm  and  fix $g : \pa E \to \R^3$ with $\|g\|_{H^{\frac12}(\pa E)} \leq 1$ 
and denote $\tilde g(x) = g(x + \psi_E(x)\nu_{F_0}(x))$. 
Then there is a matrix field  $A(\cdot)$,  which depends on $\psi_E$ and $\nabla_{\pa F_0} \psi_E$, such that  
\[
\begin{split}
\int_{\pa E} g \cdot \nabla_{\pa E} u  \,d\H^2 &= \int_{\pa F_0} \langle \tilde g,  A^T(x)\nabla_{\pa F_0} v \rangle  \,d\H^2 \\
&= \int_{\pa F_0} \langle A(x) \tilde g, \nabla_{\pa F_0} v \rangle  \,d\H^2  \leq C \|A(\cdot) \tilde g\|_{H^{\frac12}(\pa F_0)}  \|\nabla_{\pa F_0} v \|_{H^{-\frac12}(\pa F_0)} .
\end{split}
\]
By \eqref{eq:lemma2.3-1} we only need to show that 
 \begin{equation}\label{eq:lemma2.3-2}
 \|A(\cdot) \tilde g\|_{H^{\frac12}(\pa F_0)}   \leq C. 
\end{equation}

We use Lemma \ref{lem:products} (iii) with $r = \frac54$ and have 
\[
 \|A(\cdot) \tilde g\|_{H^{\frac12}(\pa F_0)}  \leq C \|A(\cdot)\|_{H^{\frac54}(\pa F_0)}  \| \tilde g\|_{H^{\frac12}(\pa F_0)} \leq C \|A(\cdot)\|_{H^{\frac54}(\pa F_0)}.  
\]
Recall that $A(\cdot)$ depends on  $\psi_E$ and $\nabla_{\pa F_0} \psi_E$, i.e., $A(x) = \tilde A(x, \psi_E(x), \nabla_{\pa F_0} \psi_E(x))$. Since $\psi_E$ is $C^{1,\frac12}$-regular,  the map $x \mapsto \nabla \tilde A(x, \psi_E(x), \nabla_{\pa F_0} \psi_E(x)) $ is $\frac12$-H\"older continuous. 
Then by using the Gagliardo seminorm as in the proof of Lemma \ref{lem:products} (iv)  we obtain  
\[
\|A(\cdot)\|_{H^{\frac54}(\pa F_0)} \leq C(1+\|\nabla_{x,s,p} \tilde A(x, \psi_E(x), \nabla_{\pa F_0} \psi_E(x)) \|_{C^{\frac12}(\pa F_0)})( 1+ \|\nabla_{\pa F_0} \psi_E\|_{H^{\frac54}(\pa F_0)}). 
\]
Hence, by Lemma \ref{lemmaduedue} we obtain \eqref{eq:lemma2.3-2}. 
\end{proof}

Assume $ E \in \mathfrak{C}^1_{\sigma_0}(F_0)$ is $C^{2,\alpha}$-regular, i.e., $\psi_E \in C^{2,\alpha}(\pa F_0)$. If $g \in C^\alpha(\pa E)$ and $u$ is the solution of the Dirichlet problem
\[
\begin{cases} 
-\Delta u = 0 \quad \text{in }\, E \\
u= g \quad \text{on }\, \partial E,
\end{cases}
\]
then $u \in C^{\alpha}(\bar E)$ and $\|u\|_{C^{\alpha}(\bar E)} \leq C \|g\|_{C^{\alpha}(\pa E)}$. Indeed, given $g : \pa E \to \R$, denote the associated solution by $\mathcal{P}(g) = u$. By the maximum principle 
it holds $\|\mathcal{P}(g) \|_{L^{\infty}(\bar E)} \leq \|g\|_{L^{\infty}(\pa E)}$. On the other hand, a standard Schauder estimate implies $\|\mathcal{P}(g) \|_{C^{2,\alpha}(\bar E)} \leq C\|g\|_{C^{2,\alpha}(\pa E)}$. 
The H\"older estimate  then  follows from interpolation. 

We  conclude the section by recalling the following harmonic estimates from  \cite[Proposition 3.6]{AFJM}. 
\begin{lemma}
\label{lem:Prop3.6}
Assume that $ E \in \mathfrak{C}^1_{\sigma_0}(F_0)$ and $\|\psi_E \|_{C^{1,\alpha}(\pa F_0)} \leq M$ for $\alpha \in (0,1)$. If   $u \in H^1(\mathbb{T}^3)$ has zero average and   is a solution of the equation 
\[
    -\Delta u = g\,\mathcal{H}^2\lfloor \partial E \qquad\text{in } \mathbb{T}^3
\]
for $g \in L^p(\pa E)$ with zero average, where $2 \leq p <\infty$, then   for  $u^+ = u \lfloor_{\T^3 \setminus E}$ and $u^- = u  \lfloor_E$ it holds  
\begin{itemize}
\item[(i)]  $\|\pa_\nu  u^+ \|_{L^p(\pa E)}  + \|\pa_\nu  u^-\|_{L^p(\pa E)} \leq C \|g\|_{L^p(\pa E)}$.
\end{itemize} 
If $g \in H^1(\pa E)$, then it holds 
\begin{itemize}
\item[(ii)]  $\|u \|_{C^\beta(\pa E)} \leq C \|g\|_{H^1(\pa E)} \qquad \text{for all } \,\, \beta \in (0,1)$.
\end{itemize}
\end{lemma}
In  \cite[Proposition 3.6]{AFJM} the result is stated for $u^\pm$ which are $C^1$-regular up to the boundary. This can be avoided by a standard approximation argument. 

\section{A priori estimates for the minimizing movement scheme}\label{submms}
We consider the equation \eqref{eq:mullins} in the three-dimensional flat torus $\T^3 = \R^3/\Z^3$.
 Let us first recall the definition of a flat flow solution for the Mullins-Sekerka flow \eqref{eq:mullins}. The construction in the case of a bounded domain is due to Luckhaus and Sturzenhecker \cite{LS}, while the two-dimensional flat torus $\T^2$ is considered in \cite{JuMoPoSpa} and the three-dimensional case $\T^3$ is considered in \cite{JMOS}, but we repeat it for the reader's convenience.

 For a given set of finite perimeter $E \subset \T^3$, with $|E|=v<1$, we consider the minimization problem 
\beq \label{def:min-prob2}
\min \Big{\{} P_{\T^3}(A) + \frac{h}{2} \int_{\T^3} |\nabla \, U_{A,E}|^2 \, dx  :\quad  |A| = |E| = v \Big{\}},  
\eeq
where the function  $ U_{A,E}\in H^1(\T^3)$ is the solution of 
\beq \label{eq:potential1}
\Delta U_{A,E} = \frac{1}{h} \left( \chi_A - \chi_E\right)
\eeq
with zero average. 

As shown in \cite{LS, Ro}, there exists a minimizer for \eqref{def:min-prob2}, but it might not be unique.  Concerning the regularity of the minimizers, we may  argue as in \cite{JuMoPoSpa} to deduce that  the minimizing set  $F$ is $C^{3,\alpha}$-regular and satisfies the associated Euler-Lagrange equation
\begin{equation}\label{goodeu}
 \mathrm{H}_F = U_{F,E}  + \lambda_F \qquad \text{on }\, \pa F
\end{equation}
 in the classical sense, where  $\lambda_F$ is the Lagrange multiplier due to the volume constraint.

We denote 
 \beq
\label{def:distance2}
\mathfrak{D}(F,E) := \int_{\T^3} |\nabla \, U_{F,E}|^2 \, dx ,
\eeq
where $U_{F,E}$ is defined in \eqref{eq:potential1}. We define the $H^{-1}_\#$-norm of a function $f$ with zero average on the torus $\T^3$  by duality  as 
\begin{equation}\label{dual}
\|f\|_{H^{-1}_\#(\T^3)} :=  \sup \Big\{ \int_{\T^3} \varphi \, f \, dx : \|\nabla \varphi\|_{L^2(\T^3)} \leq 1\Big\} .
\end{equation}
Then,  by   \eqref{eq:potential1} and  by  integration by parts we have
\[
\|\chi_F - \chi_E\|_{H^{-1}_\#(\T^3)}^2  \leq  h^2 \, \| \nabla \, U_{F,E} \|_{L^2(\T^3)}^2 = h^2 \, \mathfrak{D}(F,E).
\]
Choosing $\vphi:= - \frac{U_{F,E}}{\|\nabla U_{F,E}\|_{L^2(\T^3)}}$ in \eqref{dual}, we obtain the opposite inequality and  hence   
$$
\|\chi_F - \chi_E\|_{H^{-1}_\#(\T^3)}^2= h^2 \, \| \nabla \, U_{F,E} \|_{L^2(\T^3)}^2 = h^2 \, \mathfrak{D}(F,E)\,.
$$
In particular, we may rewrite \eqref{def:min-prob2} as
\[
\min_F \Big{\{} P_{\T^3}(F) + \frac{1}{2h} \|\chi_F - \chi_E\|_{H^{-1}_\#(\T^3)}^2  \Big{\}}
\]
with the understanding that $ \|\chi_F - \chi_E\|_{H^{-1}_\#(\T^3)}=+\infty$ if $|F|\neq |E|$.

We fix a time step $h >0$ and an initial set  $E_0\in \mathfrak C^1_{\sigma_0}(F_0)$ (with further regularity to be specified later). Let $E_1^{(h)}$ be a minimizer of \eqref{def:min-prob2} with $E_0 =E$.   We construct the discrete-in-time evolution $(E_k^{(h)})_{k\in \N}$  by induction: 
\beq\label{defff}
\begin{split}
&\bullet \,\,\, \text{set $E_0^{(h)}=E_0$;} \cr
 &\bullet \,\,\, \text{assuming that $E_k^{(h)}$  is defined,  set $E_{k+1}^{(h)}$ to be a minimizer of \eqref{def:min-prob2} with $E= E_k^{(h)}$}.
\end{split}
\eeq
Then, denote by $U_{k+1}^{(h)}$ the associated potential, that is the solution of  
\beq \label{eq:potential2}
\Delta U_{k+1}^{(h)} = \frac{1}{h} \big( \chi_{E_{k+1}^{(h)}} - \chi_{E_k^{(h)}}\big)
\eeq 
with zero average. The Euler-Lagrange equation now reads as 
\beq \label{eq:Euler-Lagr2}
 \mathrm{H}_{E_{k+1}^{(h)}} =U_{k+1}^{(h)}  + \lambda_{k+1}^{(h)} \qquad \text{on }\, \pa E_{k+1}^{(h)}.
\eeq
For $k=0$ we set $\lambda_{0}^{(h)} = 0$ and $U_{0}^{(h)}= 0$.    Using the minimality of $E_{k+1}^{(h)}$ and comparing its energy  against the previous set  $E_k^{(h)}$, we obtain 
\beq \label{eq:to-dissip}
P_{\T^3}(E_{k+1}^{(h)})  +\frac{h}{2}  \mathfrak{D}(E_{k+1}^{(h)}, E_k^{(h)}) \leq P_{\T^3}(E_k^{(h)})  ,
\eeq
where $ \mathfrak{D}(E_{k+1}^{(h)}, E_k^{(h)})$ is defined in \eqref{def:distance2}.

We define the approximate flat flow  $\{E^{(h)}_t\}_{t \geq 0}$ by setting
\beq\label{flatflow}
E^{(h)}_t = E_k^{(h)}, \quad U^{(h)}_t = U_k^{(h)} \text{and} \quad \lambda^{(h)}_t = \lambda_k^{(h)} \quad \qquad  \text{for }\, t \in [kh, (k+1) h)
\eeq
and  we call a \emph{flat flow solution}  of \eqref{eq:mullins}  any cluster point  $\{E_t\}_{t \geq 0}$ of $\{E^{(h)}_t\}_{t \geq 0}$  as $h\to 0$,  i.e., 
\[
E^{(h_n)}_t \to E_t \quad \text{ in $L^1$ for almost every }\, t >0 \, \text{ and for some } \, h_n\to 0.
\]
We also have $\nabla U^{(h)}_t \wto \nabla U_t$ weakly in  $L^2(0,\infty;L^2(\T^3))$.   Arguing exactly as in  \cite[Proposition~3.1]{Ro} and using also \cite[Lemma 6.1]{JMOS} we may conclude that there exists a flat flow  solution  of \eqref{eq:mullins}  starting from $E_0$ such that $P_{\T^3}(E_t) \leq P_{\T^3}(E_0)$, $|E_t| = |E_0|$ for every $t \geq 0$, which is H\"older continuous in time in the sense that $|E_t\Delta E_s| \leq C|t-s|^{\frac14}$, and $\{E_t\}_{t\geq 0}$ satisfies the equation \eqref{eq:mullins} in a distributional  sense.
 We note that since the flow is continuous in time, we assume it is well defined for every $t$, not merely a.e. $t$.  Moreover, by iterating \eqref{eq:to-dissip} we obtain the important dissipation inequality, i.e., for $T_1 = kh$ and  $T_2= lh$  with $k<l$ it holds  
\beq \label{eq:dissip}
\frac12 \int_{T_1+h}^{T_2+h}  \|\nabla  U^{(h)}_t  \|^2_{L^2(\T^3)} \, dt \leq P_{\T^3}(E_{T_1}^{(h)})- P_{\T^3}(E_{T_2}^{(h)}). 
\eeq
Our  aim is to show that flat flows coincide with the classical solution as long as the latter exists.

The basic starting estimate is provided by the following lemma.
\begin{lemma}\label{lm:vesa}
Let $E\in \mathfrak C^1_{\sigma_0}(F_0)$ with mean curvature $H_E\in H^{\frac12}(\pa E)$, and $\|H_E\|_{H^{\frac12}(\pa E)}\leq K$.   Then, there exists  $\Lambda=\Lambda(K)>0$, depending also on  $F_0$ and $\sigma_0$, such that
\[
\P(E)\leq \P(F)+\Lambda \|\chi_F-\chi_E\|_{H^{-1}_\#(\T^3)}
\]
for all $F\subset \T^3$ of finite perimeter, with $|F|=|E|$.
\end{lemma}
\begin{proof}
We will construct a vector field $W\in H^2(\T^3;\R^3)$ such that
\[
|W|\leq1\quad\text{in }\T^3,\qquad W=\nu_E\quad\text{on }\pa E \qquad \text{and}\qquad \|W\|_{H^2(\T^3)}\leq C(K).
\]
Indeed, the claim follows  from the above by the following calibration argument. Since $|E|=|F|$, the  properties of $W$,  the divergence theorem and duality give
\[
\begin{aligned}
\P(E)-\P(F)&\leq  \int_{\pa E} W \cdot \nu_E\,d\H^2 -  \int_{\pa^* F} W \cdot \nu_F\,d\H^2   \leq\int_{\T^3}(\chi_E-\chi_F)\div W\,dx\\
&\leq\|\chi_E-\chi_F\|_{H^{-1}_\#(\T^3)}\|\div W\|_{H^1(\T^3)}\\
&\leq C(K)\|\chi_E-\chi_F\|_{H^{-1}_\#(\T^3)},
\end{aligned}
\]
which establishes the lemma. Hence, it is enough to construct $W$. 

Throughout the proof, $C$ denotes a constant depending only on $F_0,\sigma_0$, while $C(K)$ may additionally depend on $K$. By Lemma~\ref{lemmaduedue} and the Sobolev embedding theorem on the two-dimensional surface $\pa F_0$, we have
\[
\|\psi_E\|_{W^{2,4}(\pa F_0)}\leq C\|\psi_E\|_{H^{\frac52}(\pa F_0)}\leq C(K).
\]
We now want to  extend the normal graph parametrization to a diffeomorphism of the torus. To this end, we fix a tubular neighbourhood of $\pa F_0$ of width $\rho$ and a function $\eta\in C_c^\infty((-\rho,\rho))$, with $\eta=1$ near zero, and set
\[
\Theta_E\bigl(x+t\nu_{F_0}(x)\bigr)=x+\bigl(t+\eta(t)\psi_E(x)\bigr)\nu_{F_0}(x),\qquad x\in\pa F_0,\quad |t|<\rho
\]
and  we let $\Theta_E$ be the identity outside the tube. Taking $\sigma_0$ sufficiently small, we have $1+\eta'(t)\psi_E(x)\geq1/2$ so that $\Theta_E$ is a $C^1$-diffeomorphism. Writing $Q_E:=\Theta_E^{-1}$, we obtain
\[
\|D\Theta_E\|_{L^\infty}+\|DQ_E\|_{L^\infty}\leq C.
\]
In particular, both Jacobian determinants are uniformly bounded above and away from zero.

Differentiating the formula for $\Theta_E$ with respect to the tubular coordinates, we see that its second derivatives are linear combinations of $\psi_E$, $\nabla_{\pa F_0}\psi_E$, and $\nabla_{\pa F_0}^2\psi_E$, with uniformly bounded smooth coefficients. Thus, we obtain
\[
\|D^2\Theta_E\|_{L^4(\T^3)}\leq C\|\psi_E\|_{W^{2,4}(\pa F_0)}\leq C(K).
\]
Since matrix inversion is smooth on uniformly invertible matrices and composition with a $C^1$ bi-Lipschitz map preserves $W^{1,4}$ regularity, from $DQ_E=(D\Theta_E)^{-1}\circ Q_E$ we infer  $DQ_E\in W^{1,4}$. Differentiating, we obtain, for each component $Q_E^k$ of $Q_E$,
\[
D^2Q_E^k=-DQ_E^T\left[\sum_{\ell=1}^3(DQ_E)_{k\ell}\bigl(D^2\Theta_E^\ell\circ Q_E\bigr)\right]DQ_E.
\]
The $L^\infty$ bounds on $DQ_E$ and a change of variables now yield
\[
\|D^2Q_E\|_{L^4(\T^3)}\leq C\|D^2\Theta_E\circ Q_E\|_{L^4(\T^3)}\leq C\|D^2\Theta_E\|_{L^4(\T^3)}\leq C(K).
\]
We now set
\[
n_E:=\nu_E\circ\Theta_E\big|_{\pa F_0}.
\]
It is then straightforward to check that 
\[
n_E=\frac{\nu_{F_0}-(I+\psi_E B_{F_0})^{-1}\nabla_{\pa F_0}\psi_E}{\sqrt{1+\left|(I+\psi_E B_{F_0})^{-1}\nabla_{\pa F_0}\psi_E\right|^2}},
\]
where $B_{F_0}=D_{\pa F_0}\nu_{F_0}$ and the inverse is taken on the tangent space. Since $\psi_E\in H^{\frac52}$, its tangential gradient belongs to $H^{\frac32}$. Moreover, $I+\psi_E B_{F_0}$ is uniformly invertible. Using the fact that matrix inversion  and composition with the smooth map  $z\mapsto(1+|z|^2)^{-1/2}$ preserve $H^{\frac32}$ regularity, and applying Lemma~\ref{lem:products}(i), with $r=3/2$, to the products in the preceding formula,  we conclude that
\[
\|n_E\|_{H^{\frac32}(\pa F_0)}\leq C(K).
\]

We now apply a right inverse of the trace operator \cite[Theorem~1.5.1.3]{G} on the fixed smooth surface $\pa F_0$. This gives a vector field $N\in H^2(\T^3;\R^3)$ such that
\[
N|_{\pa F_0}=n_E,\qquad \|N\|_{H^2(\T^3)}\leq C\|n_E\|_{H^{\frac32}(\pa F_0)}\leq C(K).
\]
Finally, setting $Z:=N\circ Q_E$, we obtain an extension of $\nu_E$. To check its $H^2$ regularity, we use the chain rule and the bounds on the Jacobians and on $Q_E$ to estimate
\[
\|Z\|_{H^2(\T^3)}\leq C\left(\|N\|_{H^2(\T^3)}+\|DN\|_{L^4(\T^3)}\|D^2Q_E\|_{L^4(\T^3)}\right)\leq C(K).
\]
Note that the last inequality follows since $N\in H^2(\T^3;\R^3)$ and thus  by Sobolev embedding  $\|DN\|_{L^4(\T^3)}\leq C\|DN\|_{H^1(\T^3)}\leq C\|N\|_{H^2(\T^3)}\leq C(K)$. 

We now choose a smooth function $\vartheta:[0,\infty)\to[0,1]$, equal to zero on $[0,1/4]$ and to one on $[1/2,\infty)$. Define  $\mathcal P(z)$ for $z \neq 0$ by
\[
\mathcal P(z)=\vartheta(|z|)\frac{z}{|z|},
\]
$\mathcal P(0)= 0$ and $W:=\mathcal P(Z)$, so  that  $|W|\leq1$, $W=\nu_E$ on $\pa E$,  and  $\|W\|_{H^2(\T^3)}\leq C(K)$ (here we used again that composition with a smooth map preserves the bounds).
This concludes the construction of $W$ and the proof of the lemma. 
\end{proof}

As a consequence we conclude that if $E$ satisfies the assumptions of the lemma and $F$ is a minimizer of \eqref{def:min-prob2}, then it holds 
\beq \label{hh}
\|\chi_F-\chi_E\|_{H^{-1}_\#}\leq 2\Lambda(K) h.
\eeq
Indeed, by minimality  and by Lemma~\ref{lm:vesa}, we have
\[
\P(F)+\frac{1}{2h} \|\chi_F - \chi_E\|_{H^{-1}_\#(\T^3)}^2\leq \P(E)\leq \P(F)+\Lambda(K) \|\chi_F - \chi_E\|_{H^{-1}_\#(\T^3)}\,
\]
whence the conclusion follows. 
Using the above estimate we have the following 

\begin{lemma}\label{lm:vesa2}
Let $E\in \mathfrak C^1_{\sigma_0}(F_0)$ with mean curvature $H_E\in H^{\frac12}(\pa E)$ and let $F$ be a minimizer of \eqref{def:min-prob2}.
Then
\beq\label{eq:vesa2.1.1}
\P(F)\leq \P(G)+3\Lambda\|\chi_G-\chi_F\|_{H^{-1}_\#}\qquad\text{for all }G\subset\T^3,\ |G|=|F|,
\eeq
where $\Lambda$ is the constant provided by Lemma~\ref{lm:vesa}.
Moreover, there exists $\Lambda_0>0$, depending only on $\Lambda,\sigma_0$ and $F_0$, such that
\beq\label{eq:vesa2.0}
\P(F)\leq \P(G)+\Lambda_0|F\Delta G|^{5/6}\qquad\text{for all }G\subset\T^3.
\eeq
\end{lemma}

In the proof of the above lemma we will make use of the following technical tool:

\begin{lemma}\label{lm:ef}
There exist $\eps_0, c_1, C_1>0$ with the following property. Let $E\subset \T^3$ be a set of finite perimeter  and $B_R $ a ball such that
$$
|E\cap B_{\frac{R}{2}}|\leq\eps R^3,\quad |E\cap B_R|\geq \frac{\omega_3 R^3}{32},
$$
with $\eps\in(0,\eps_0)$ and $\omega_3$ is the volume of the unit ball $B_1 \subset \R^3$. Then  for all $\tau\in[0,1/8)$ there exists a bi-Lipschitz map $\Phi_\tau:\T^3\to\T^3$,  with $\Phi_\tau(x)=x$ on  $\T^3 \setminus B_R $, $\Phi_0=Id$, such that, setting $E_\tau=\Phi_\tau(E)$, the map $\tau\mapsto|E_\tau|$ is continuous and
\beq\label{ef1}
 \P(E)-\P(E_\tau)\geq -24 \tau \P(E), \quad | E_\tau|-|E|\geq c_1\tau R^3, \quad| E_\tau\Delta E|\leq C_1\tau \P(E)\,.
\eeq
\end{lemma}
\noindent The construction of $\Phi_\tau$ and the proof of the first two inequalities can be deduced from the proof of \cite[Theorem 1.1]{EF}, while the last inequality is proven in \cite[eq. (2.13)]{AFM}.

\begin{proof}[\textbf{Proof of Lemma~\ref{lm:vesa2}}]
We divide the proof into  several steps.

\noindent
{\it Step 1.} (Proof of \eqref{eq:vesa2.1.1}) Let $|G|=|F|$. We argue as in \cite[Proposition~4.1]{CFJK}. Let us first assume that $\|\chi_G-\chi_E\|_{H^{-1}_\#(\T^3)}\leq 4\Lambda h$.
By the minimality of $F$ we may estimate:
\[
\begin{split}
\P(F)&\leq \P(G)+\frac{1}{2h}\big(\|\chi_G-\chi_E\|^2_{H^{-1}_\#}-\|\chi_F-\chi_E\|^2_{H^{-1}_\#}\big)\\
&\leq \P(G)+\frac{1}{2h}\big(\|\chi_G-\chi_E\|_{H^{-1}_\#}+\|\chi_F-\chi_E\|_{H^{-1}_\#}\big)\|\chi_G-\chi_F\|_{H^{-1}_\#}.
\end{split}
\]
Combining this estimate with \eqref{hh} and  $\|\chi_G-\chi_E\|_{H^{-1}_\#(\T^3)}\leq 4\Lambda h$  gives \eqref{eq:vesa2.1.1}.
\par\noindent
If instead $\|\chi_G-\chi_E\|_{H^{-1}_\#(\T^3)}>4\Lambda h$, using again the minimality of $F$, Lemma~\ref{lm:vesa}, and \eqref{hh}, we have
\[
\begin{split}
\P(F)\leq \P(E)&\leq \P(G)+\Lambda\|\chi_G-\chi_E\|_{H^{-1}_\#}\\
&\leq \P(G)+2\Lambda\big(\|\chi_G-\chi_E\|_{H^{-1}_\#}-\|\chi_F-\chi_E\|_{H^{-1}_\#}\big)\\
&\leq \P(G)+2\Lambda\|\chi_G-\chi_F\|_{H^{-1}_\#}.
\end{split}
\]
This completes the proof of \eqref{eq:vesa2.1.1}.
\par\noindent
{\it Step 2.} (Proof of \eqref{eq:vesa2.0} under a volume constraint)
Assume $|G|=|F|$. By the Sobolev embedding and the zero average of $U_{G,F}$, we have
\begin{align*}
\|\chi_G-\chi_F\|^2_{H^{-1}_\#}&=h^2\int_{\T^3}|\nabla U_{G,F}|^2\,dx=\int_{\T^3}(\chi_F-\chi_G)hU_{G,F}\,dx\\
&\leq \|\chi_G-\chi_F\|_{L^{\frac65}}\|hU_{G,F}\|_{L^6}\leq C\|\chi_G-\chi_F\|_{L^{\frac65}}\|h\nabla U_{G,F}\|_{L^2},
\end{align*}
for some constant $C>0$, from which we infer
\[
\|\chi_G-\chi_F\|_{H^{-1}_\#}\leq C\|\chi_G-\chi_F\|_{L^{\frac65}}=C|F\Delta G|^{5/6}.
\]
Combining the latter inequality with \eqref{eq:vesa2.1.1}, we get \eqref{eq:vesa2.0} with $\Lambda_0$ replaced by $\Lambda'=3C\Lambda$ in this case.
\par\noindent
{\it Step 3.} We claim that if $\widetilde F\subset\T^3$ is a set of finite perimeter satisfying $|\widetilde F|=v\in[v_0,1-v_0]$ and $\P(\widetilde F)\leq\kappa$, for some $v_0\in(0,1/2)$ and $\kappa>0$, then there exists $\widetilde\Lambda$, depending only on $\kappa,v_0$ and $\Lambda$, such that any minimizer of
\beq\label{funzionalozzo}
G\mapsto \P(G)+\Lambda'|\widetilde F\Delta G|^{\frac56}+\widetilde\Lambda\big||G|-v\big|^{\frac56}
\eeq
satisfies $|G|=v$.

To this end we argue by contradiction assuming that there exist sequences $F_n,G_n\subset\T^3$ and $v_n\in[v_0,1-v_0]$, such that $|F_n|=v_n$, $\P(F_n)\leq\kappa$ and $G_n$ minimizes the functional \eqref{funzionalozzo} with $\widetilde F,v,\widetilde\Lambda$ replaced by $F_n,v_n,n$, respectively, with $|G_n|\ne v_n$ for all $n$. Replacing $F_n,G_n$ by their complements and $v_n$ by $1-v_n$ when necessary, we may assume that $|G_n|<v_n$ for all $n$. Note also that by minimality
\[
\P(G_n)+n\big||G_n|-v_n\big|^{\frac56}\leq \P(F_n)\leq\kappa.
\]
Thus, up to a subsequence, we may assume that $v_n\to v\in[v_0,1-v_0]$ and that the minimizers $G_n$ converge in $L^1$ to a set of finite perimeter $G_\infty$. Since $\big||G_n|-v_n\big|\to0$, we have $|G_\infty|=v\in(0,1)$.

Fix $0<\eps<\eps_0$, where $\eps_0$ is as in Lemma~\ref{lm:ef}. Arguing as in Step 1 of the proof of Theorem~1.1 in \cite{EF}, we have that there exists a ball $B_R\subset\T^3$ such that
\[
|G_\infty\cap B_{\frac R2}|<\eps R^3,\qquad |G_\infty\cap B_R|>\frac{\omega_3R^3}{32},
\]
and the same inequalities hold for $G_n$ in place of $G_\infty$ for $n$ sufficiently large. Thus, by Lemma~\ref{lm:ef}, recalling that $v_n-|G_n|\to0$, for $n$ sufficiently large we may find $\tau_n\in(0,1/8)$ and a bi-Lipschitz map $\Phi_n:\T^3\to \T^3$ such that, setting $\widetilde G_n=\Phi_n(G_n)$, $|\widetilde G_n|=v_n$ and \eqref{ef1} holds with $E_\tau$ and $E$ replaced by $\widetilde G_n$ and $G_n$, respectively. Thus,
\begin{align*}
&\P(\widetilde G_n)+\Lambda'|F_n\Delta\widetilde G_n|^{\frac56}+n\big||\widetilde G_n|-v_n\big|^{\frac56}\\
&=\P(\widetilde G_n)+\Lambda'|F_n\Delta\widetilde G_n|^{\frac56}+n\big||G_n|-v_n\big|^{\frac56}-n(|\widetilde G_n|-|G_n|)^{\frac56}\\
&\leq \P(G_n)+24\tau_n\P(G_n)+\Lambda'|F_n\Delta G_n|^{\frac56}+\Lambda'|G_n\Delta\widetilde G_n|^{\frac56}
+n\big||G_n|-v_n\big|^{\frac56}-n(|\widetilde G_n|-|G_n|)^{\frac56}\\
&\leq \P(G_n)+24\tau_n\P(G_n)+\Lambda'|F_n\Delta G_n|^{\frac56}+n\big||G_n|-v_n\big|^{\frac56}
+\Lambda'(C_1\tau_n\P(G_n))^{\frac56}-n(c_1\tau_nR^3)^{\frac56}\\
&\leq \P(G_n)+\Lambda'|F_n\Delta G_n|^{\frac56}+n\big||G_n|-v_n\big|^{\frac56}
+C'\tau_n^{\frac56}-n(c_1\tau_nR^3)^{\frac56}
\end{align*}
for a suitable constant $C'$ depending only on $\Lambda'$ and $\kappa$. Since $R$ is independent of $n$, this contradicts the minimality of $G_n$ for $n$ large enough. This proves the claim of Step 3.
\par\noindent
{\it Step 4.} (Conclusion) Since $E\in\mathfrak C^1_{\sigma_0}(F_0)$, there exist $v_0\in(0,1/2)$ and $\kappa>0$, depending only on $F_0,\sigma_0$, such that
\[
v_0\leq |F|=|E|\leq1-v_0,\qquad \P(F)\leq\P(E)\leq\kappa.
\]
By Step 3, every minimizer of \eqref{funzionalozzo} with $\widetilde F=F$ and $v=|F|$ has volume $|F|$, and the constant $\widetilde\Lambda$ depends only on $\Lambda,F_0,\sigma_0$. From Step 2 we then deduce that $F$ itself minimizes this functional. Therefore, recalling that $\big||G|-|F|\big|\leq|F\Delta G|$, we obtain \eqref{eq:vesa2.0} with $\Lambda_0=\Lambda'+\widetilde\Lambda$.
\end{proof}

We will also need the following lemma.
\begin{lemma}\label{lem:omega-mini}
Let $K>0$. There exists $\delta(K)>0$, depending also on $F_0$ and $\sigma_0$, with the following property: Let $E_0\in\mathfrak C^1_{\sigma_0/2}(F_0)$ and $E\in\mathfrak C^1_{\sigma_0}(F_0)$ satisfy $|E|=|E_0|$, with
\[
\|H_{E_0}\|_{H^{\frac12}(\pa E_0)}\leq K,\qquad \|H_E\|_{H^{\frac12}(\pa E)}\leq K,
\]
and let $F$ be a minimizer of \eqref{def:min-prob2} with previous set $E$. If
\[
\|\chi_F-\chi_{E_0}\|_{H^{-1}_\#(\T^3)}<\delta(K),
\]
then $F\in\mathfrak C^1_{\sigma_0}(F_0)$.
\end{lemma}

\begin{proof}
We begin with the interpolation estimate in   \cite[Lemma~4.4]{JuMoPoSpa}. There exists $C>0$ such that if $0<\varrho<1$ and $u\in BV(\T^3)$ has zero average, then
\[
\|u\|_{L^1(\T^3)}\leq\varrho|Du|(\T^3)+\frac{C}{\varrho}\|u\|_{H^{-1}_\#(\T^3)}.
\]
Applying this inequality to $\chi_F-\chi_{E_0}$ and optimizing in $\varrho$, recalling that $\P(F)\leq\P(E)\leq C$ and $\P(E_0)\leq C$, we get
\[
|F\Delta E_0|\leq C\|\chi_F-\chi_{E_0}\|_{H^{-1}_\#(\T^3)}^{1/2},
\]
where $C$ depends only on $F_0,\sigma_0$.

Assume now by contradiction that the conclusion fails. We can then find sequences $E_{0,j},E_j,F_j$ satisfying the assumptions with the same $K$, such that
\[
\|\chi_{F_j}-\chi_{E_{0,j}}\|_{H^{-1}_\#(\T^3)}\to0,\qquad F_j\notin\mathfrak C^1_{\sigma_0}(F_0).
\]
By Lemma~\ref{lemmaduedue}, the functions $\psi_{E_{0,j}}$ are uniformly bounded in $H^{\frac52}(\pa F_0)$. Thus, by compact embedding and up to a subsequence,
\[
\psi_{E_{0,j}}\to\psi_*\quad\text{in }C^1(\pa F_0),\qquad \|\psi_*\|_{C^1(\pa F_0)}\leq\frac{\sigma_0}{2}.
\]
Let $E_*$ be the set associated with $\psi_*$. The first estimate gives $F_j\to E_*$ in $L^1(\T^3)$. Moreover, by Lemma~\ref{lm:vesa2}, the sets $F_j$ satisfy \eqref{eq:vesa2.0} with a uniform constant $\Lambda_0\leq C(K)$. Taking $G=E_{0,j}$ in that inequality and using the $C^1$ convergence of the graph parametrizations and lower semicontinuity, we also obtain $\P(F_j)\to\P(E_*)$.

By the density estimates and the $\eps$-regularity theory of $\omega$-minimizers of the perimeter (see \cite{T}), arguing as in the proof of Lemma~2.8 in \cite{CFJK}, we conclude that the boundaries $\pa F_j$ converge in $C^1$ to $\pa E_*$. In particular, for $j$ sufficiently large, $\pa F_j$ is a normal graph over $\pa F_0$, with
\[
\psi_{F_j}\to\psi_*\quad\text{in }C^1(\pa F_0).
\]
Hence $\|\psi_{F_j}\|_{C^1(\pa F_0)}<\sigma_0$ for $j$ large, contradicting $F_j\notin\mathfrak C^1_{\sigma_0}(F_0)$.
\end{proof}

The following lemma relates the $H^{-1}_\#(\T^3)$-norm of $\chi_F-\chi_E$ with the $H^{-\frac12}$-norm of $\psi_F-\psi_E$, provided that both sets are in $\mathfrak C^1_{\sigma_0}(F_0)$ with $\sigma_0$ small.

\begin{lemma}\label{max}
There exist $\sigma_0>0$ and $C>0$ depending only on  $F_0$ such that if
$E,F\in \mathfrak C^1_{\sigma_0}(F_0)$ with $|F|=|E|$, then
\beq\label{max1}
\|\psi_F-\psi_E\|_{H^{-\frac12}(\pa F_0)}\leq C\|\chi_F-\chi_E\|_{H^{-1}_\#(\T^3)}.
\eeq
\end{lemma}
\begin{proof}
Denote by $J_0(\cdot,s)$ the tangential Jacobian on $\pa F_0$ of the map $x\mapsto x+s\nu_{F_0}(x)$, that is 
\[
J_0(x,s):= 1+sH_{F_0}(x)+s^2K_{F_0}(x),
\]
where $K_{F_0}$ denotes the Gaussian curvature, i.e., the product of the principal curvatures.  For $\Psi=\psi_F-\psi_E$ define
\[
a_\Psi(x):=\int_0^1 J_0\bigl(x,\psi_E(x)+\theta\Psi(x)\bigr)\,d\theta .
\]
Equivalently,
\begin{equation}\label{Psiidentity}
\int_{\psi_E(x)}^{\psi_F(x)}J_0(x,s)\,ds
=
\Psi(x)a_\Psi(x).
\end{equation}
 Since $\psi_E$ and $\psi_F$ are small in $C^1$ and $J_0(x,0)=1$, by choosing $\sigma_0$ small enough we have
\begin{equation}\label{eq:aPsi_bounds}
\frac12\leq a_\Psi\leq 2,
\qquad
\|a_\Psi\|_{C^1(\pa F_0)}+\|a_\Psi^{-1}\|_{C^1(\pa F_0)}\leq C.
\end{equation}

Let $f\in H^{\frac12}(\pa F_0)$ with  $\|f\|_{H^{\frac12}(\pa F_0)}\leq 1$. We shall prove an estimate for $\left|\int_{\pa F_0}\Psi f\,d\H^2\right|$ and then take the supremum over such $f$.
Define $g_E$ on $\pa E$ by
\begin{equation}\label{gEdef}
 g_E\bigl(x+\psi_E(x)\nu_{F_0}(x)\bigr)
 :=\frac{f(x)}{a_\Psi(x)}.
\end{equation}
The map $x\mapsto x+\psi_E(x)\nu_{F_0}(x)$ is a  $C^1$-diffeomorphism from $\pa F_0$ to $\pa E$; hence, by \eqref{eq:aPsi_bounds},
\begin{equation}\label{gEtracebound}
\|g_E\|_{H^{\frac12}(\pa E)}\leq C.
\end{equation}
Let $\widetilde g\in H^1(\T^3)$ be an extension of $g_E$ such that
\begin{equation}
\|\widetilde g\|_{H^1(\T^3)}
\leq
C\|g_E\|_{H^{\frac12}(\pa E)}
\leq C.
\label{eq:g_extension_bound}
\end{equation}
We show  that
\begin{equation}\label{errorclaim}
\left|
\int_{\pa F_0}\Psi f\,d\H^2
-
\int_{\T^3}\widetilde g(\chi_F-\chi_E)\,dx
\right|
\leq
C\sigma_0^{1/2}\|\Psi\|_{H^{-\frac12}(\pa F_0)}.
\end{equation}
Changing variables by $y=x+s\nu_{F_0}(x)$, we obtain 
\begin{align*}
\int_{\T^3}\widetilde g(\chi_F-\chi_E)\,dy
&=
\int_{\pa F_0}\int_{\psi_E(x)}^{\psi_F(x)}
\widetilde g\bigl(x+s\nu_{F_0}(x)\bigr)J_0(x,s)\,ds\,d\H^2(x).
\end{align*}
On the other hand, by \eqref{gEdef} and \eqref{Psiidentity}
\begin{align*}
\int_{\pa F_0}\Psi f\,d\H^2
&=
\int_{\pa F_0}
g_E\bigl(x+\psi_E(x)\nu_{F_0}(x)\bigr)
\int_{\psi_E(x)}^{\psi_F(x)}J_0(x,s)\,ds\,d\H^2(x).
\end{align*}
Therefore the difference between the two terms is
\begin{align*}
\mathcal R
&=
\int_{\pa F_0}\int_{\psi_E(x)}^{\psi_F(x)}
\Bigl[
\widetilde g\bigl(x+s\nu_{F_0}(x)\bigr)
-
\widetilde g\bigl(x+\psi_E(x)\nu_{F_0}(x)\bigr)
\Bigr]J_0(x,s)\,ds\,d\H^2(x).
\end{align*}
Using the fundamental theorem of calculus along the normal segments and Cauchy's inequality, we get
\[
\begin{split}
|\mathcal R|
&\leq
C\int_{\pa F_0}|\Psi(x)|
\int_{I_x}|\nabla \widetilde g(x+r\nu_{F_0}(x))|\,dr\,d\H^2(x)\\
&\leq
C\left(\int_{\pa F_0}|\Psi|^3\,d\H^2\right)^{1/2}
\|\nabla \widetilde g\|_{L^2(\T^3)},
\end{split}
\]
where $I_x$ denotes the interval with endpoints $\psi_E(x)$ and $\psi_F(x)$. From \eqref{eq:g_extension_bound} we obtain
$$
|\mathcal R|
\leq
C\|\Psi\|_{L^3(\pa F_0)}^{3/2}.
$$
Then \eqref{errorclaim} immediately follows if
the following interpolation inequality holds
\begin{equation}\label{nick}
\|\Psi\|_{L^3(\pa F_0)}
\leq
C\|\Psi\|_{H^{-\frac12}(\pa F_0)}^{2/3}
\|\Psi\|_{W^{1,\infty}(\pa F_0)}^{1/3}.
\end{equation}
Before proving \eqref{nick} let us show how  \eqref{errorclaim} implies the result. Indeed, recalling also \eqref{gEtracebound}, we get
$$
\|\Psi\|_{H^{-\frac12}(\pa F_0)}=\sup_{\|f\|_{H^{\frac12}}\leq1}\int_{\pa F_0}\Psi\,f\,d\H^2\leq C\|\chi_F-\chi_E\|_{H^{-1}_\#(\T^3)}+C\sigma_0^{\frac12}\|\Psi\|_{H^{-\frac12}(\pa F_0)}
$$
and the thesis follows by taking $\sigma_0$ sufficiently small.

It remains to prove \eqref{nick}. Applying Proposition~\ref{prop:interpolation} with  $s_1=1$, $p_1=3$, $p_2=3/2$, and $\theta=1/2$, we obtain
\[
\|\Psi|\Psi|\|_{H^{\frac12}}\leq C\|\Psi|\Psi|\|_{W^{1,3}}^{\frac12} \|\Psi|\Psi|\|_{L^{\frac32}}^{\frac12}=
C\|\Psi|\Psi|\|_{W^{1,3}}^{\frac12} \|\Psi\|_{L^3},
\]
where all norms are taken on $\pa F_0$ and $|\Psi|$ is the absolute value of $\Psi$. By  the chain rule we obtain 
\[
\|\Psi|\Psi|\|_{W^{1,3}}\leq C\|\Psi\|_{W^{1,\infty}}\|\Psi\|_{L^3},
\]
and thus
\[
\|\Psi|\Psi|\|_{H^{\frac12}}\leq C\|\Psi\|_{W^{1,\infty}}^{\frac12}\|\Psi\|_{L^3}^{\frac32}.
\]
Therefore, by duality,
\[
\|\Psi\|_{L^3}^3=\int_{\pa F_0}\Psi\,(\Psi|\Psi|)\,d\H^2
\leq \|\Psi\|_{H^{-\frac12}}\|\Psi|\Psi|\|_{H^{\frac12}}
\leq C\|\Psi\|_{H^{-\frac12}}\|\Psi\|_{W^{1,\infty}}^{\frac12}\|\Psi\|_{L^3}^{\frac32},
\]
which establishes  \eqref{nick}.

\end{proof}

In this section we are going to prove the convergence for small times of the discrete flow defined in \eqref{flatflow} to a sufficiently strong solution of the Mullins-Sekerka flow. In the next section we will show that this notion of solution coincides with the classical one as long as the latter exists. The next proposition contains the main iteration estimate needed for the convergence of the flat flow. 

\begin{remark}\label{utile}
In the rest of the paper we will use the following inequality:
\[
\|f\|_{H^1(\pa F_0)}^2\leq C\big(\|\nabla_{\pa F_0}f\|_{L^2(\pa F_0)}^2+\|f\|_{H^{-\frac12}(\pa F_0)}^2\big)
\]
for every $f\in H^1(\pa F_0)$, with a constant $C$ depending only on $F_0$. Indeed, denoting by $\Sigma_1,\dots,\Sigma_m$ the connected components of $\pa F_0$, by the Poincar\'e inequality applied on each component we have
\[
\|f\|_{L^2(\pa F_0)}^2\leq C\|\nabla_{\pa F_0}f\|_{L^2(\pa F_0)}^2+C\sum_{j=1}^m\left|\int_{\Sigma_j}f\,d\H^2\right|^2.
\]
For each $j$, the function $\chi_{\Sigma_j}$, viewed as a function on $\pa F_0$, is smooth. Therefore, by duality,
\[
\left|\int_{\Sigma_j}f\,d\H^2\right|\leq\|f\|_{H^{-\frac12}(\pa F_0)}\|\chi_{\Sigma_j}\|_{H^{\frac12}(\pa F_0)},
\]
and the desired inequality follows by summing over $j$.
\end{remark}

\begin{proposition}\label{mainestimate}
There exists $\sigma_0$ depending on  $F_0$ such that if  $K>0$ and 
$E,F\in \mathfrak C^1_{\sigma_0}(F_0)$, $ \|H_E\|_{H^{\frac12}(\pa E)}\leq K$ and $F$ is a  minimizer of \eqref{def:min-prob2}, then
\beq\label{main3}
\|\nabla U_{F,E}\|_{L^2(\T^3)}^2+\frac1h\|\nabla_{\pa F_0}(\psi_F-\psi_E)\|_{L^2(\pa F_0)}^2\leq\|\nabla\tilde U_E\|_{L^2(\T^3)}^2+C(K)h.
\eeq
Here $\tilde U_E\in H^1(\T^3)$ is the harmonic extension of $H_E$ to $\T^3\setminus\pa E$. The constant $C(K)$ depends also on $F_0$ and $\sigma_0$.
Moreover, the Lagrange multiplier $\lambda_F$ in \eqref{goodeu} satisfies
 \beq\label{main2}
  |\lambda_F|\leq  C'\big(1+\|\nabla U_{F,E}\|_{L^2(\T^3)}\big),
  \eeq
  where $C'\geq1$ depends only on $F_0, \sigma_0$ and $v$.

In particular, if $E$ is a minimizer of
$$
\min \Big{\{} P_{\T^3}(A) + \frac{h}{2} \int_{\T^3} |\nabla U_{A,D}|^2 \, dx  :\quad  |A| = |D| = v \Big{\}},  
$$
for some $D \in \mathfrak C^1_{\sigma_0}(F_0)$,
then
\beq\label{main1}
\|\nabla U_{F,E}\|_{L^2(\T^3)}^2 - \|\nabla U_{E,D}\|_{L^2(\T^3)}^2
+\frac1h\|\nabla_{\partial{F_0}} (\psi_F -\psi_E)\|_{L^2(\partial F_0)}^2 \leq C(K)h   .
 \eeq
\end{proposition}
\begin{proof}
We first observe that \eqref{main3} implies \eqref{main1}. Indeed, under the additional assumption that $E$ is a minimizer with reference set $D$, the Euler-Lagrange equation gives $H_E=U_{E,D}+\lambda_E$ on $\pa E$, where $\lambda_E$ is the corresponding Lagrange multiplier. Since $\tilde U_E$ minimizes the Dirichlet energy among all $H^1(\T^3)$ functions with trace $H_E$ on $\pa E$, we have
\[
\|\nabla\tilde U_E\|_{L^2(\T^3)}^2\leq\|\nabla(U_{E,D}+\lambda_E)\|_{L^2(\T^3)}^2=\|\nabla U_{E,D}\|_{L^2(\T^3)}^2,
\]
and \eqref{main1} follows. In the rest of the proof we set $U_F=U_{F,E}$; when proving \eqref{main2}, we write $\lambda=\lambda_F$.

We begin by proving  \eqref{main2} with an argument similar  to \cite[Lemma 6.2]{JMOS}. To this end we fix a ball $B_r(x_0)\subset \T^3\setminus(F_0\cup\mathcal N_{\sigma_0} (\pa F_0))$ and  $\eta\in C^\infty_c(B_r(x_0))$ such that $\int_{\T^3}\eta=1$. 
Let $\xi\in C^\infty(\T^3)$ be the unique solution in $\T^3$ with zero average of
$$
-\Delta\xi=1-\eta.
$$
Note that the Euler-Lagrange equation satisfied by $F$ can be written as
$$
\int_{\pa F}\div_{\pa F}X\,d\H^2=\int_F\div\big((U_F+\lambda)X\big)\,dx
$$
for any smooth vector field $X$. Taking $X=\nabla\xi$ we then get
$$
\int_{\pa F}\div_{\pa F}\nabla\xi\,d\H^2=\int_{\pa F}(U_F+\lambda)\nabla\xi\cdot\nu_F\,d\H^2.
$$
On the other hand
\[
\begin{split}
|\lambda|v&=|\lambda|\bigg|\int_F(1-\eta)\,dx\bigg|=|\lambda|\bigg|\int_F-\Delta\xi\,dx\bigg|=|\lambda|\bigg|\int_{\pa F}\nabla\xi\cdot\nu_F\,d\H^2\bigg|\\
& =\bigg|\int_{\pa F}(U_F\nabla\xi\cdot\nu_F-\div_{\pa F}\nabla\xi)\,d\H^2\bigg|\leq\bigg|\int_F\div(U_F\nabla\xi)\,dx\bigg|+\|\nabla^2\xi\|_{L^\infty(\T^3)}\P(F)\\
&\leq\int_{\T^3}(|U_F||\Delta\xi|+{|\nabla U_F||\nabla\xi|})\,dx+\|\nabla^2\xi\|_{L^\infty(\T^3)}\P(F)\\
&\leq C\|\xi\|_{C^2(\T^3)}(\|\nabla U_F\|_{L^2(\T^3)}+\P(F))\leq C(1+\|\nabla U_F\|_{L^2(\T^3)}),
\end{split}
\]
where the constant $C$ depends only on $F_0$ and $\sigma_0$. This establishes \eqref{main2}.

Observe that from \eqref{main2} and the Euler-Lagrange equation \eqref{goodeu}, we get that
\beq\label{stimahf}
\begin{split}
\|H_F\|_{H^{\frac12}(\pa F)}&=\|U_F+\lambda_F\|_{H^{\frac12}(\pa F)}\leq C(1+\|\nabla U_F\|_{L^2(\T^3)})\\
&=C\big(1+\tfrac{1}{h}\|\chi_F-\chi_E\|_{H^{-1}_\#(\T^3)}\big)\leq C(1+2\Lambda(K))=C(K),
\end{split}
\eeq
where in the last inequality we used \eqref{hh}.

We now use the identity
\beq\label{tredue}
\begin{split}
&\frac12\int_{\T^3}\big(|\nabla U_F|^2-|\nabla\tilde U_E|^2\big)\,dx+\frac12\int_{\T^3}|\nabla(U_F-\tilde U_E)|^2\,dx\\
&=\int_{\T^3}\nabla U_F\cdot\nabla(U_F-\tilde U_E)\,dx
=-\int_{\T^3}\Delta U_F\,(U_F-\tilde U_E)\,dx\\
&=-\frac1h\int_{\T^3}(\chi_F-\chi_E)(U_F-\tilde U_E)\,dx\\
&=-\frac1h\int_{\T^3}(\chi_F-\chi_E)(U_F+\lambda_F-\tilde U_E)\,dx,
\end{split}
\eeq
where we used $|F|=|E|$ to add $\lambda_F$ in the last integral. By assumption, $\pa E$ and $\pa F$ are normal graphs over $\pa F_0$ of functions $\psi_E$ and $\psi_F$ with $C^1$ norms less than $\sigma_0$. For $x\in\pa F_0$ and $|s|<\sigma_0$, we set $\Phi(x,s)=x+s\nu_{F_0}(x)$, whose tangential Jacobian with respect to $x$ is $J_{\pa F_0}\Phi(x,s)=1+sH_{F_0}(x)+s^2K_{F_0}(x)$, where $K_{F_0}$ denotes the Gaussian curvature. Thus, we have
\beq\label{tretre}
\begin{split}
&-\int_{\T^3}  (\chi_F -\chi_E)  \cdot ( U_F+ \lambda_F  -  \tilde  U_E  ) \, dx \\
&=- \int_{\partial F_0} \int_{\psi_E(x)}^{\psi_F(x)} ( U_F+\lambda_F  -  \tilde U_E)(x + s \nu_{F_0} ) J_{\pa F_0}\Phi(x,s) \, ds\, d\H^2\\
&=-\int_{\partial F_0} \int_{\psi_E(x)}^{\psi_F(x)} ( U_F(x + \psi_F(x) \nu_{F_0}) + \lambda_F  -  \tilde U_E(x + \psi_E(x)\nu_{F_0} ))   J_{\pa F_0}\Phi(x,s) \, ds\, d\H^2 \\
&\quad +R_E+R_F,
\end{split}
\eeq
where
\begin{equation}
\label{eq:error-term1}
\begin{split}
R_F &=- \int_{\partial F_0} \int_{\psi_E(x)}^{\psi_F(x)} (U_F(x + s \nu_{F_0})  -U_F(x + \psi_F(x) \nu_{F_0}) )  J_{\pa F_0}\Phi(x,s) \, ds d\H^2
\end{split}
\end{equation}
and
\[
R_E=\int_{\pa F_0}\int_{\psi_E(x)}^{\psi_F(x)}\big(\tilde U_E(x+s\nu_{F_0}(x))-\tilde U_E(x+\psi_E(x)\nu_{F_0}(x))\big)J_{\pa F_0}\Phi(x,s)\,ds\,d\H^2(x).
\]
 The most subtle technical part of the proof is to estimate these terms. We leave this to the end of the proof, and proceed with the argument so that we do not lose the main idea. 

We continue by  recalling the  following expression for the mean curvature (see \cite[Lemma~2.5]{CFJK}),  
 \begin{equation}\label{meancurv}
 \begin{split}
H_F(x + \psi_F(x) \nu_{F_0})
& = - \Delta_ {\partial F_0 } \psi_F + H_{F_0} - \langle A_0(x, \psi_F, \nabla_{\pa F_0} \psi_F ),   \nabla^2_{\pa F_0} \psi_F  \rangle  - a_0(x, \psi_F,\nabla_{\pa F_0} \psi_F)\\
& =: -\Delta_ {\partial F_0 } \psi_F + H_{F_0} -\widetilde A_F
\end{split}
\end{equation}
 for some smooth functions $A_0,a_0$ such that $A_0(x,0,0)=a_0(x,0,0)=0$. A similar formula holds for $H_E$ with $\psi_F$ replaced by $\psi_E$. 
Using the Euler-Lagrange equation $H_F=U_F+\lambda_F$ on $\pa F$ and the boundary condition $\tilde U_E=H_E$ on $\pa E$, we obtain
\beq\label{treuno}
\begin{split}
&{-\int_{\pa F_0}\int_{\psi_E}^{\psi_F}\big(U_F(x+\psi_F\nu_{F_0})+\lambda_F-\tilde U_E(x+\psi_E\nu_{F_0})\big)J_{\pa F_0}\Phi(x,s)\,ds\,d\H^2}\\
&=- \int_{\partial F_0} \int_{\psi_E}^{\psi_F} ( H_F(x + \psi_F \nu_{F_0}) -  H_E(x + \psi_E\nu_{F_0} ))  J_{\pa F_0}\Phi(x,s) \, ds d\H^2 \\
& \quad=-\int_{\partial F_0} (\psi_F -\psi_E ) ( H_F(x + \psi_F \nu_{F_0}) -  H_E(x + \psi_E\nu_{F_0} ))   \,  d\H^2 \\
&\quad- \frac12\int_{\partial F_0} (\psi_F^2 -\psi_E^2) H_{F_0}(x)( H_F(x + \psi_F\nu_{F_0}) -  H_E(x + \psi_E\nu_{F_0} ))   \,  d\H^2\\
&\quad-\frac13\int_{\partial F_0}(\psi_F^3 -\psi_E^3)K_{F_0}(x)\big( H_F(x + \psi_F\nu_{F_0}) -  H_E(x + \psi_E\nu_{F_0} ))   \,  d\H^2\\
&=:-\int_{\partial F_0} (\psi_F -\psi_E ) ( H_F(x + \psi_F \nu_{F_0}) -  H_E(x + \psi_E\nu_{F_0} ))   \,  d\H^2 + R \\
&=  \int_{\partial F_0} (\psi_F -\psi_E )\Delta_ {\partial F_0 }  (\psi_F -\psi_E )    \,  d\H^2  +\int_{\pa F_0} (\psi_F -\psi_E )(\widetilde A_F-\widetilde A_E) \,  d\H^2+R\\
&=-  \int_{\partial F_0} |\nabla_{\partial{F_0}} (\psi_F(x) -\psi_E(x) )|^2    \,  d\H^2  +\int_{\pa F_0} (\psi_F -\psi_E )(\widetilde A_F-\widetilde A_E) \,  d\H^2+R.
\end{split}
\eeq
To estimate the two remainder terms we argue as follows. First, setting $\Psi=\psi_F-\psi_E$, we get, recalling that $\|\psi_E\|_{C^1(\pa F_0)}, \|\psi_F\|_{C^1(\pa F_0)}\leq\sigma_0$,
\begin{align*}
&\int_{\pa F_0} (\psi_F -\psi_E )(\widetilde A_F-\widetilde A_E)\,d\H^2
=\int_{\pa F_0}\langle A_0(x, \psi_F, \nabla_{\pa F_0} \psi_F ),   \nabla^2_{\pa F_0} \Psi\rangle\,\Psi\,d\H^2 \\
& + \int_{\pa F_0}\langle A_0(x, \psi_F, \nabla_{\pa F_0} \psi_F )- A_0(x, \psi_E, \nabla_{\pa F_0} \psi_E ),   \nabla^2_{\pa F_0} \psi_E \rangle\Psi\,d\H^2\\
& + \int_{\pa F_0}[ a_0(x, \psi_F,\nabla_{\pa F_0}\psi_F)-a_0(x,\psi_E,\nabla_{\pa F_0}\psi_E)]\,\Psi\,d\H^2\\
& \leq \int_{\pa F_0}\langle A_0(x, \psi_F, \nabla_{\pa F_0} \psi_F ),   \nabla^2_{\pa F_0} \Psi\rangle\,\Psi\,d\H^2 + C  \int_{\pa F_0} (|\Psi| + |\nabla_{\pa F_0} \Psi|)(1+ |\nabla_{\partial F_0}^2 \psi_E|)|\Psi|\,d\H^2,
\end{align*}
where $C$ is a constant depending only on the Lipschitz constants of $A_0$ and $ a_0$,  on   $\sigma_0$ and  on $F_0$.
 By the chain rule and the $C^1$-bounds on $\psi_F$, we have
\[
|A_0(x,\psi_F,\nabla_{\pa F_0}\psi_F)|\leq C\sigma_0,\qquad
|\nabla_{\pa F_0}(A_0(x,\psi_F,\nabla_{\pa F_0}\psi_F))|\leq C(1+|\nabla_{\pa F_0}^2\psi_F|).
\]
Integrating by parts the first integral on the right-hand side of the preceding inequality, we therefore obtain
\[
\begin{split}
\int_{\pa F_0}\Psi(\widetilde A_F-\widetilde A_E)\,d\H^2
&\leq C\sigma_0\|\nabla_{\pa F_0}\Psi\|_{L^2(\pa F_0)}^2\\
&\quad+C\int_{\pa F_0}(1+|\nabla_{\pa F_0}^2\psi_E|+|\nabla_{\pa F_0}^2\psi_F|)(|\Psi|^2+|\Psi||\nabla_{\pa F_0}\Psi|)\,d\H^2,
\end{split}
\]
where $C$ is independent of $K$. By Lemma~\ref{lemmaduedue} and \eqref{stimahf}, we have
$\|\psi_E\|_{H^{\frac52}(\pa F_0)}+\|\psi_F\|_{H^{\frac52}(\pa F_0)}\leq C(K)$,
and hence
\[
1+\|\nabla_{\pa F_0}^2\psi_E\|_{L^3(\pa F_0)}+\|\nabla_{\pa F_0}^2\psi_F\|_{L^3(\pa F_0)}\leq C(K).
\]
To estimate the remaining integral, we first recall that \eqref{eq:non-trivial-interpolation2} and Young's inequality give
\[
\|\Psi\|_{L^6(\pa F_0)}^2\leq C\|\Psi\|_{H^1(\pa F_0)}^{\frac{14}{9}}\|\Psi\|_{H^{-\frac12}(\pa F_0)}^{\frac49}\leq \eta\|\Psi\|_{H^1(\pa F_0)}^2+C_\eta\|\Psi\|_{H^{-\frac12}(\pa F_0)}^2
\]
for every $\eta>0$. Applying Remark~\ref{utile} and choosing $\eta$ sufficiently small in terms of $\delta$, we obtain
\[
\|\Psi\|_{L^6(\pa F_0)}^2\leq \delta\|\nabla_{\pa F_0}\Psi\|_{L^2(\pa F_0)}^2+C_\delta\|\Psi\|_{H^{-\frac12}(\pa F_0)}^2
\]
for every $\delta>0$, where $C_\delta$ depends only on $F_0$ and $\delta$. By H\"older's inequality, we have
\[
\begin{split}
&\int_{\pa F_0}(1+|\nabla_{\pa F_0}^2\psi_E|+|\nabla_{\pa F_0}^2\psi_F|)(|\Psi|^2+|\Psi||\nabla_{\pa F_0}\Psi|)\,d\H^2\\
&\qquad\leq C(K)\big(\|\Psi\|_{L^3(\pa F_0)}^2+\|\Psi\|_{L^6(\pa F_0)}\|\nabla_{\pa F_0}\Psi\|_{L^2(\pa F_0)}\big).
\end{split}
\]
Since $\|\Psi\|_{L^3(\pa F_0)}\leq C\|\Psi\|_{L^6(\pa F_0)}$, another application of Young's inequality yields
\[
\begin{split}
&C(K)\big(\|\Psi\|_{L^3(\pa F_0)}^2+\|\Psi\|_{L^6(\pa F_0)}\|\nabla_{\pa F_0}\Psi\|_{L^2(\pa F_0)}\big)\\
&\qquad\leq \frac{\eps}{2}\|\nabla_{\pa F_0}\Psi\|_{L^2(\pa F_0)}^2+C_{\eps,K}\|\Psi\|_{L^6(\pa F_0)}^2\\
&\qquad\leq \eps\|\nabla_{\pa F_0}\Psi\|_{L^2(\pa F_0)}^2+C_{\eps,K}\|\Psi\|_{H^{-\frac12}(\pa F_0)}^2,
\end{split}
\]
where in the last step we used the preceding interpolation estimate with $\delta$ sufficiently small in terms of $\eps$ and $K$, and enlarged $C_{\eps,K}$. Combining these estimates, we conclude that
\[
\int_{\pa F_0}\Psi(\widetilde A_F-\widetilde A_E)\,d\H^2\leq C(\sigma_0+\eps)\|\nabla_{\pa F_0}\Psi\|_{L^2(\pa F_0)}^2+C_{\eps,K}\|\Psi\|_{H^{-\frac12}(\pa F_0)}^2.
\] Note that the two integrals in $R$ in \eqref{treuno} can be written as
$$
R=   \int_{\partial F_0}(\psi_F -\psi_E)a(x,\psi_F,\psi_E)\big( H_F(x + \psi_F\nu_{F_0}) -  H_E(x + \psi_E\nu_{F_0} ))\,d\H^2,
$$
where $a$ is a $C^1$-function such that $a(x,0,0)=0$, whose $C^1$-norm depends only on $F_0$. Since $\|a(\cdot,\psi_F,\psi_E)\|_{L^\infty(\pa F_0)}+\|\nabla_{\pa F_0}(a(\cdot,\psi_F,\psi_E))\|_{L^\infty(\pa F_0)}\leq C\sigma_0$, we may repeat the preceding integration by parts with $a(\cdot,\psi_F,\psi_E)\Psi$ in place of $\Psi$ and estimate the resulting terms in the same way, thus getting
$$
\int_{\pa F_0} (\psi_F -\psi_E )(\widetilde A_F-\widetilde A_E)\,d\H^2+R\leq C\sigma_0\int_{\pa F_0}|\nabla_{\pa F_0}\Psi|^2\,d\H^2 +\eps\|\nabla_{\pa F_0}\Psi\|_{L^2(\pa F_0)}^2+C_{K,\eps}\|\Psi\|_{H^{-\frac12}(\pa F_0)}^2.
$$
Combining this estimate with \eqref{tredue}, \eqref{tretre} and \eqref{treuno}, and choosing $\eps$ and $\sigma_0$ sufficiently small, we obtain
\beq\label{trequattro}
\begin{split}
&\frac h2\int_{\T^3}\big(|\nabla U_F|^2-|\nabla\tilde U_E|^2\big)\,dx+\frac h2\int_{\T^3}|\nabla(U_F-\tilde U_E)|^2\,dx+\frac34\|\nabla_{\pa F_0}\Psi\|_{L^2(\pa F_0)}^2\\
&\qquad\leq C(K)\|\Psi\|_{H^{-\frac12}(\pa F_0)}^2+R_E+R_F.
\end{split}
\eeq

Let us now estimate the error term $R_F$ in \eqref{eq:error-term1}.  Let us write it first by changing variables $s(x,\tau) = \psi_F(x) - \tau ( \psi_F(x) - \psi_E(x) ) $ and set $X(x) =x + \psi_F(x) \nu_{F_0} $ for short. Then, 
\[
\begin{split}
R_F&= - \int_{\partial F_0} \int_0^1\Psi(x) \big(U_F(x + \psi_F(x) \nu_{F_0} - \tau \Psi(x)  \nu_{F_0}) -U_F(x + \psi_F(x) \nu_{F_0}) \big)  J_{\pa F_0}\Phi(x,s(x,\tau)) \, d\tau\, d\H^2\\
&=-\int_0^1  \int_{\partial F_0} \Psi(x) \big(U_F(X - \tau \Psi(x)  \nu_{F_0}) -U_F(X) \big)   J_{\pa F_0}\Phi(x,s(x,\tau)) \, d\H^2\, d\tau.
\end{split}
\]
We write 
\[ 
\begin{split}
 U_F (X - \tau \Psi(x) {\nu_{F_0}}) - U_F(X) &= \int_0^1 \frac{d}{d\mu} \left( U_F (X - \mu \tau \Psi(x)  \nu_{F_0}) \right) \, d \mu    \\ 
&=-\tau  \Psi(x)  \int_0^1 \partial_{\nu_{F_0}} U_F (X - \mu \tau \Psi(x)  \nu_{F_0})  \, d \mu
\end{split}
\]
and  obtain  the  following identity
\beq\label{eq:error-term2}
R_F=\int_0^1 \tau \int_0^1   \int_{\partial F_0} \Psi^2(x)   \partial_{\nu_{F_0}} U_F (X - \mu \tau \Psi(x)  \nu_{F_0}) J_{\pa F_0}\Phi(x,s(x,\tau)) \, d\H^2  \, d \mu \, d\tau.
\eeq

To simplify the notation we denote by $\Phi_{\theta}$ for $\theta \in [0,1]$  the map 
\[
x\in\pa F_0\mapsto X - \theta \Psi(x)  \nu_{F_0}(x)=x+\big(\psi_F(x)-\theta(\psi_F(x)-\psi_E(x))\big)\nu_{F_0}(x).
\]
Note that from the assumption on $H_E$, \eqref{stimahf} and Lemma~\ref{lemmaduedue} we have that  $\Phi_{\theta}$ and its inverse are   $H^{\frac52}$-regular maps with norms bounded in terms of $F_0$, $K$ and $\sigma_0$ (possibly by taking $\sigma_0$ smaller).  We  denote the set $E_{\theta}$  enclosed by the boundary $\Phi_{\theta}(\pa F_0) = \partial E_{\theta}$, with the obvious choice of orientation, i.e., so that $E_\theta$ is close to $F_0$. 
We define 
\beq\label{eq:def-g}
g(x) = \Psi^2(x)  J_{\pa F_0}\Phi(x,s(x,\tau)) \qquad \text{and}\qquad g_{\theta}(x) = g(\Phi_\theta^{-1}(x))\, J_{\partial E_{\theta}}(\Phi_{\theta}^{-1})(x)
\eeq
Here $J_{\partial E_\theta}$ denotes the tangential Jacobian; on $\pa E_\theta$, the notation $\nu_{F_0}$ stands for $\nu_{F_0}\circ\Phi_\theta^{-1}$.
  Then we may write \eqref{eq:error-term2}  by changing variables and splitting  $\nabla U_F$ into tangential and normal components 
\beq\label{eq:error-term2-2}
\begin{split}
R_F &=\int_0^1 \tau \int_0^1   \int_{\partial E_{\mu\tau}} g_{\mu\tau}(x) \partial_{\nu_{F_0}} U_F (x) \, d\H^2  \, d \mu \, d\tau\\
&= \int_0^1 \tau \int_0^1   \int_{\partial E_{\mu\tau}} g_{\mu\tau}(x) \langle \nu_{F_0} , \nabla_{\partial E_{\mu\tau}} U_F (x) \rangle  \, d\H^2  \, d \mu \, d\tau\\
&\,\,\,\,\,\,\,\,\,\, \,\,\,\,\,\,\,\,\,\,+  \int_0^1 \tau \int_0^1   \int_{\partial E_{\mu\tau}} g_{\mu\tau}(x) \langle \nu_{F_0},\nu_{E_{\mu\tau}} \rangle  \pa_\nu U_F (x)  \, d\H^2  \, d \mu \, d\tau.
\end{split}
\eeq

To control the first term on the right-hand side of \eqref{eq:error-term2-2}, we use Lemma~\ref{H-12}, the trace theorem and the bound on $\|\nabla U_F\|_{L^2(\T^3)}$ following from \eqref{hh}. The constants are uniform in $\mu,\tau$, since the preceding $H^{\frac52}$-bounds on the intermediate graphs also give uniform $H^{\frac12}$-bounds on their mean curvatures by \eqref{meancurv}. We obtain
\[
\begin{split}
\int_{\partial E_{\mu\tau}} g_{\mu\tau}(x)  \langle \nu_{F_0} , \nabla_{\partial E_{\mu\tau}} U_F (x) \rangle  \, d\H^2 &\leq \|g_{\mu\tau} \nu_{F_0}\|_{H^{\frac12}(\partial E_{\mu \tau})} \|\nabla_{\partial E_{\mu\tau}} U_F\|_{H^{-\frac12}(\partial E_{\mu \tau})}\\
&\leq C\|g_{\mu\tau}  \nu_{F_0}\|_{H^{\frac12}(\partial E_{\mu \tau})} \|U_F\|_{H^{\frac12}(\partial E_{\mu \tau})} \\
&\leq C\|g_{\mu\tau}  \nu_{F_0}\|_{H^{\frac12}(\partial E_{\mu \tau})} 
\end{split}
\]
Using the definition of $g_{\mu\tau}$ from \eqref{eq:def-g} and  the estimates (iii) and (v) from Lemma \ref{lem:products}  we may estimate
\beq\label{eq:error-term3-3}
\|g_{\mu\tau}  \nu_{F_0}\|_{H^{\frac12}(\partial E_{\mu \tau})} \leq C \| \Psi^2\|_{H^{\frac12}(\partial F_0)}. 
\eeq
Therefore we have 
\beq\label{eq:error-term3}
\Big|\int_{\partial E_{\mu\tau}} g_{\mu\tau}(x)  \langle \nu_{F_0} , \nabla_{\partial E_{\mu\tau}} U_F (x) \rangle  \, d\H^2\Big| \leq C \| \Psi^2\|_{H^{\frac12}(\partial F_0)}.
\eeq

To control the last term in \eqref{eq:error-term2-2}, we set $f=g_{\mu\tau}\langle\nu_{F_0},\nu_{E_{\mu\tau}}\rangle$ on $\partial E_{\mu\tau}$ and denote by $\tilde f$ its harmonic extension to $\T^3 \setminus \partial E_{\mu\tau}$. By the definition of $g_{\mu\tau}$, we have
\[
|f(\Phi_{\mu\tau}(x))|\leq C|\Psi(x)|^2.
\]
Moreover, taking into account also  Lemma~\ref{lem:products}, applied to the coefficients in $f$ as in \eqref{eq:error-term3-3}, we obtain 
\[
\|\nabla\tilde f\|_{L^2(\T^3)}\leq C(K)\|f\|_{H^{\frac12}(\partial E_{\mu\tau})}\leq C(K)\|\Psi^2\|_{H^{\frac12}(\pa F_0)}.
\]
By Proposition~\ref{prop:interpolation}
 we also have
\[
\begin{split}
\|\Psi^2\|_{H^{\frac12}(\pa F_0)}
&\leq C\|\Psi^2\|_{W^{1,3}(\pa F_0)}^{\frac12} \|\Psi^2\|_{L^{\frac32}(\pa F_0)}^{\frac12}\\
&\leq C\|\Psi\|_{W^{1,\infty}(\pa F_0)}^{\frac12}\|\Psi\|_{L^3(\pa F_0)}^{\frac32}.
\end{split}
\]
Since $\|\Psi\|_{W^{1,\infty}(\pa F_0)}\leq C\sigma_0$, it follows that
\[
\|\nabla\tilde f\|_{L^2(\T^3)}\leq C(K)\|\Psi\|_{L^3(\pa F_0)}^{\frac32}.
\]
We now estimate the integral of $|\tilde f|$ over the region between $\partial E$ and $\partial F$ by integrating along the normal segments. For $x\in\pa F_0$, let $I_x$ be the interval with endpoints $\psi_E(x)$ and $\psi_F(x)$. Since $\Phi_{\mu\tau}(x)$ lies on the corresponding segment, the fundamental theorem of calculus and the Cauchy--Schwarz inequality imply, for a.e. $x\in\pa F_0$ and $s\in I_x$,
\[
\begin{split}
|\tilde f(x+s\nu_{F_0}(x))| &\leq   |f(\Phi_{\mu\tau}(x))| + |\tilde f(x+s\nu_{F_0}(x))- f(\Phi_{\mu\tau}(x))| \\
&\leq  |f(\Phi_{\mu\tau}(x))| +  |\Psi(x)|^{\frac12}\left(\int_{I_x}|\nabla\tilde f(x+r\nu_{F_0}(x))|^2\,dr\right)^{\frac12}.
\end{split}
\]
Integrating first in $s$ and then in $x$ and using the bounds on the Jacobian of the tubular coordinates, we obtain
\[
\begin{split}
\int_{\T^3}|\tilde f|\,|\chi_F-\chi_E|\,dx
&\leq C\int_{\pa F_0}|\Psi(x)||f(\Phi_{\mu\tau}(x))|\,d\H^2(x)\\
&\quad+C\int_{\pa F_0}|\Psi(x)|^{\frac32}\left(\int_{I_x}|\nabla\tilde f(x+r\nu_{F_0}(x))|^2\,dr\right)^{\frac12}\,d\H^2(x)\\
&\leq C\|\Psi\|_{L^3(\pa F_0)}^3+C\|\Psi\|_{L^3(\pa F_0)}^{\frac32}\|\nabla\tilde f\|_{L^2(\T^3)}\\
&\leq C(K)\|\Psi\|_{L^3(\pa F_0)}^3.
\end{split}
\]
Finally, by the divergence theorem, the equation for $U_F$ and the uniform bound on $\|\nabla U_F\|_{L^2(\T^3)}$, we have
\[
\begin{split}
\left|\int_{\partial E_{\mu\tau}}f\,\pa_\nu U_F\,d\H^2\right|
&\leq \|\nabla\tilde f\|_{L^2(\T^3)}\|\nabla U_F\|_{L^2(\T^3)}+\frac1h\int_{\T^3}|\tilde f|\,|\chi_F-\chi_E|\,dx\\
&\leq C(K)\|\Psi^2\|_{H^{\frac12}(\pa F_0)}+\frac{C(K)}{h}\|\Psi\|_{L^3(\pa F_0)}^3
\end{split}
\]
and in turn
\beq\label{eq:error-term4}
\Big|\int_{\partial E_{\mu\tau}}g_{\mu\tau}\langle\nu_{F_0},\nu_{E_{\mu\tau}}\rangle\,\pa_\nu U_F\,d\H^2\Big|\leq C(K)\|\Psi^2\|_{H^{\frac12}(\pa F_0)}+\frac{C(K)}{h}\|\Psi\|_{L^3(\pa F_0)}^3,
\eeq
with constants independent of $\mu,\tau\in[0,1]$ and $h$.

Combining \eqref{eq:error-term2-2}, \eqref{eq:error-term3} and \eqref{eq:error-term4} gives
\[
 |R_F| \leq C \| \Psi^2\|_{H^{\frac12}(\partial F_0)} + \frac{C}{h} \|\Psi\|_{L^3(\partial F_0)}^3.
\]
We use Lemma \ref{lem:products} (the estimate (ii) with $\frac34<s < \frac{4}{5}$) and  interpolation \eqref{eq:non-trivial-interpolation1} 
\beq\label{interp999}
  \|\Psi^2\|_{H^{\frac12}(\partial F_0)}   \leq  C  \|\Psi\|_{H^s(\partial F_0)}^2   \leq C\|\Psi\|_{H^1(\partial F_0)}^{\frac{4s+2}{3}}\|\Psi\|_{H^{-\frac12}(\partial F_0)}^{\frac{4-4s}{3}} \leq \eps\|\Psi\|_{H^1(\partial F_0)}^2+C_\eps\|\Psi\|_{H^{-\frac12}(\partial F_0)}^2.
\eeq
We use \eqref{eq:non-trivial-interpolation2}  with $p=3$ and have 
\[
\|\Psi\|_{L^3(\partial F_0)}\leq  C\|\Psi\|_{H^1(\pa F_0)}^{\frac{5}{9}} \|\Psi\|_{H^{-\frac12}(\pa F_0)}^{\frac{4}{9}}. 
\]
Lemma \ref{max} and \eqref{hh} imply 
\[
\|\Psi\|_{H^{-\frac12}(\pa F_0)}\leq C\|\chi_F-\chi_E\|_{H^{-1}_\#(\T^3)} \leq Ch. 
\]
Therefore we have by the two inequalities  above and applying Young’s inequality
\beq\label{interp1000}
\frac{C}{h}\|\Psi\|_{L^3(\partial F_0)}^3 \leq C \|\Psi\|_{H^1(\pa F_0)}^{\frac{5}{3}}  \|\Psi\|_{H^{-\frac12}(\pa F_0)}^{\frac{1}{3}} \leq \eps\|\Psi\|_{H^1(\partial F_0)}^2+C_{K,\eps}\|\Psi\|_{H^{-\frac12}(\partial F_0)}^2.
\eeq
Collecting the above {inequalities} we deduce that, given $\eps>0$ small, we get
\beq\label{tredieci}
|R_F|\leq C\eps\|\Psi\|_{H^1(\partial F_0)}^2+C_\eps\|\Psi\|_{H^{-\frac12}(\partial F_0)}^2\leq C\eps\|\nabla_{\pa F_0}\Psi\|_{L^2(\partial F_0)}^2+C_{K,\eps}\|\Psi\|_{H^{-\frac12}(\partial F_0)}^2
\eeq
for possibly larger constants $C$ and $C_\eps$, where the last inequality follows from Remark \ref{utile}.

To estimate $R_E$, we set
\[
S_F=\int_{\pa F_0}\int_{\psi_E(x)}^{\psi_F(x)}\big(U_F(x+s\nu_{F_0}(x))-U_F(x+\psi_E(x)\nu_{F_0}(x))\big)J_{\pa F_0}\Phi(x,s)\,ds\,d\H^2(x).
\]
This term can be estimated exactly as in \eqref{eq:error-term2-2}--\eqref{eq:error-term4}, so that we obtain
\[
S_F\leq C(K)\|\Psi^2\|_{H^{\frac12}(\pa F_0)}+\frac{C(K)}h\|\Psi\|_{L^3(\pa F_0)}^3.
\]
Indeed, these estimates use only the bounds already obtained for the two graphs and $U_F$, together with the equation satisfied by  $ U_F$. 
On the other hand, applying the fundamental theorem of calculus along the normal segments as in the estimate of $\int_{\T^3}|\tilde f|\,|\chi_F-\chi_E|\,dx$ before  \eqref{eq:error-term4},  we obtain
\[
\begin{split}
|R_E-S_F|
&\leq C\|\Psi\|_{L^3(\pa F_0)}^{\frac32}\|\nabla(\tilde U_E-U_F)\|_{L^2(\T^3)}\\
&\leq \frac h4\|\nabla(U_F-\tilde U_E)\|_{L^2(\T^3)}^2+\frac Ch\|\Psi\|_{L^3(\pa F_0)}^3.
\end{split}
\]
Using the interpolation estimates \eqref{interp999}-\eqref{interp1000} and Remark~\ref{utile}, we therefore obtain, for every $\eps>0$,
\[
R_E\leq\frac h4\|\nabla(U_F-\tilde U_E)\|_{L^2(\T^3)}^2+\eps\|\nabla_{\pa F_0}\Psi\|_{L^2(\pa F_0)}^2+C_{\eps,K}\|\Psi\|_{H^{-\frac12}(\pa F_0)}^2.
\]
Combining this estimate with \eqref{tredieci} and \eqref{trequattro}, and taking $\eps$ sufficiently small, we conclude that
\[
\begin{split}
&\frac h2\big(\|\nabla U_F\|_{L^2(\T^3)}^2-\|\nabla\tilde U_E\|_{L^2(\T^3)}^2\big)+\frac h4\|\nabla(U_F-\tilde U_E)\|_{L^2(\T^3)}^2+\frac12\|\nabla_{\pa F_0}\Psi\|_{L^2(\pa F_0)}^2\\
&\qquad\leq C(K)\|\Psi\|_{H^{-\frac12}(\pa F_0)}^2\leq C(K)h^2,
\end{split}
\]
where the last inequality follows from \eqref{max1} and \eqref{hh}.  This proves \eqref{main3}.
\end{proof}

\begin{theorem}\label{convergence} Let $F_0$ be a smooth set. There is  $\sigma_0>0$ such that the following holds. If  $E_0\in \mathfrak C^1_{\sigma_0/2}(F_0)$ is such that $\|H_{E_0}\|_{H^{\frac12}(\partial E_0)} \leq K_0$, then there exist $T_0>0$ and $h_0>0$, depending on $F_0, \sigma_0$ and $K_0$,  such that the sets $E^{(h)}_k$ defined in Section~\ref{submms} are all in $\mathfrak C^1_{\sigma_0}(F_0)$ and the functions $\psi_{E^{(h)}_k}$ are equibounded in $H^{\frac52}(\pa F_0)$ for all $h,k$ such that $h<h_0$ and $hk\leq T_0$. Moreover,  denoting by $\psi^{(h)}(\cdot,t)$  their piecewise affine time interpolants, the family  $\{\psi^{(h)}\}$ is equibounded in $H^1(0,T_0;H^1(\pa F_0))\cap L^\infty(0,T_0;H^{\frac52}(\pa F_0))$ and there exists $\psi$, with $\psi(\cdot,0)=\psi_{E_0}$, $\|\psi(\cdot,t)\|_{C^1(\pa F_0)}\leq\sigma_0$ such that, up to a not relabelled subsequence,
\beq\label{convergence0}
\psi^{(h)}\wto\psi \quad\text{in $H^1(0,T_0;H^1(\pa F_0))$,}\qquad \psi^{(h)}(\cdot,t)\to\psi(\cdot,t)\quad\text{in $H^{\frac52}(\pa F_0)$ for a.e. $t\in(0,T_0)$.}
\eeq
Finally, the family $(E_t)_{t\in [0,T_0)}$ associated with $\psi(\cdot,t)$ as in \eqref{cfrak} is a weak solution of \eqref{eq:mullins}, that is $\psi \in H^1(0,T_0;H^1(\pa F_0))\cap L^\infty(0,T_0;H^{\frac52}(\pa F_0))$ and  for a.e. $t\in(0,T_0)$
\beq\label{convergence0.5}
\int_{\pa F_0}f(x+\psi\nu_{F_0})\pa_t\psi J_\psi\,d\H^2=-\int_{T^3}\nabla f\cdot\nabla U_t\,dx \quad \text{for all $f\in H^1(\T^3)$},
\eeq
where $J_\psi:=J_0(\cdot,\psi)=1 + \psi H_{F_0} + \psi^2 K_{F_0}$, $K_{F_0}$ is the Gaussian curvature of $\partial F_0$, and  
\[
\begin{cases}
U_t=H_{E_t} &  \text{ on $\pa E_t$,}  \cr
\Delta U_t=0 & \text{ in $\T^3\setminus\pa E_t$.} 
\end{cases}
\]
\end{theorem}
\begin{proof} Throughout this proof we will not explicitly highlight the dependence of the constants on  $F_0, \sigma_0, K_0$  since they are fixed.

 Given $h>0$, recall first that by \eqref{hh} it holds
\[
\|\chi_{E_1^{(h)}}-\chi_{E_0}\|_{H^{-1}_\#}\leq\Lambda_1h,
\]
where $\Lambda_1>0$ depends only on $F_0,\sigma_0,K_0$. In turn, this implies that $\|\nabla U_1^{(h)}\|_{L^2(\T^3)}\leq\Lambda_1$, see \eqref{eq:potential2}. For $h$ sufficiently small, we may apply Lemma~\ref{lem:omega-mini} with $E=E_0$ and $F=E_1^{(h)}$, obtaining $E_1^{(h)}\in\mathfrak C^1_{\sigma_0}(F_0)$. Using the Euler-Lagrange equation \eqref{eq:Euler-Lagr2}, \eqref{main2}, the zero average of $U_1^{(h)}$ and the trace theorem, we get
\[
\begin{aligned}
\|H_{E_1^{(h)}}\|_{H^{\frac12}(\pa E_1^{(h)})}
&\leq C\|U_1^{(h)}+\lambda_1^{(h)}\|_{H^1(\T^3)}\\
&\leq C_1(1+\|\nabla U_1^{(h)}\|_{L^2(\T^3)})\leq C_1(1+\Lambda_1).
\end{aligned}
\]
Let us now set
\[
K:=C_1(1+2\Lambda_1)+K_0
\]
and choose $T_0>0$ so small that
\[
2\Lambda(K)T_0<\frac{\delta(K)}2,\qquad C(K)T_0<3\Lambda_1^2,
\]
where $\delta(K)$ is provided by Lemma~\ref{lem:omega-mini} and $C(K)$ is the constant in \eqref{main1}. We also choose $h_0<T_0$ small enough that the previous conclusions hold and $\Lambda_1h_0<\delta(K)/2$.

We now iterate the argument. To apply Lemma~\ref{lem:omega-mini} at each step, we estimate the distance of the new minimizer from the initial set $E_0$. Suppose that
\[
E_i^{(h)}\in\mathfrak C^1_{\sigma_0}(F_0),\qquad \|H_{E_i^{(h)}}\|_{H^{\frac12}(\pa E_i^{(h)})}\leq K\qquad\text{for }i=1,\ldots,k,
\]
where $kh\leq T_0$. By \eqref{hh} and the triangle inequality,
\[
\begin{aligned}
\|\chi_{E_{k+1}^{(h)}}-\chi_{E_0}\|_{H^{-1}_\#}
&\leq\Lambda_1h+\sum_{i=1}^k\|\chi_{E_{i+1}^{(h)}}-\chi_{E_i^{(h)}}\|_{H^{-1}_\#}\\
&\leq\Lambda_1h+2\Lambda(K)kh<\delta(K).
\end{aligned}
\]
Since the scheme preserves the volume and $\|H_{E_0}\|_{H^{\frac12}(\pa E_0)}\leq K_0<K$, all the assumptions of Lemma~\ref{lem:omega-mini} are satisfied with $E=E_k^{(h)}$ and $F=E_{k+1}^{(h)}$. We therefore obtain $E_{k+1}^{(h)}\in\mathfrak C^1_{\sigma_0}(F_0)$.

We may now apply \eqref{main1} to $F=E_{k+1}^{(h)}$, $E=E_k^{(h)}$ and $D=E_{k-1}^{(h)}$. Summing this inequality over the preceding steps and iterating the argument, we obtain
\begin{equation}\label{convergence1}
\begin{split}
&\|\chi_{E_{k+1}^{(h)}}-\chi_{E_0}\|_{H^{-1}_\#}\leq\Lambda_1h+2\Lambda(K)hk<\delta(K),\qquad E_{k+1}^{(h)}\in\mathfrak C^1_{\sigma_0}(F_0),\\
&\|\nabla U_{k+1}^{(h)}\|_{L^2(\T^3)}^2+\frac1h\sum_{i=1}^k\int_{\pa F_0}|\nabla_{\pa F_0}(\psi_{E_{i+1}^{(h)}}-\psi_{E_i^{(h)}})|^2\,d\H^2\leq\Lambda_1^2+C(K)hk,\\
&\|H_{E_{k+1}^{(h)}}\|_{H^{\frac12}(\pa E_{k+1}^{(h)})}\leq C_1(1+\sqrt{\Lambda_1^2+C(K)hk})<K.
\end{split}
\end{equation}
Thus, by induction, \eqref{convergence1} holds for every $h<h_0$ and every integer $k\geq0$ such that $kh\leq T_0$.

For every $t\in(0,T_0)$, let $k$ satisfy $kh\leq t<(k+1)h$. The previous estimates control both $E_k^{(h)}$ and $E_{k+1}^{(h)}$, including the case $(k+1)h>T_0$. Since $\psi^{(h)}(\cdot,t)$ is a convex combination of their graph functions, Lemma~\ref{lemmaduedue} and the assumptions on $E_0$ give
\begin{equation}\label{convergence1.5}
\sup_{h<h_0}\sup_{t\in(0,T_0)}\|\psi^{(h)}(\cdot,t)\|_{H^{\frac52}(\pa F_0)}<\infty.
\end{equation}
Let $\tilde U_{E_0}$ be the harmonic extension of $H_{E_0}$in  $\T^3 \setminus \pa E_0$. We have $\|\nabla\tilde U_{E_0}\|_{L^2(\T^3)}\leq C\|H_{E_0}\|_{H^{\frac12}(\pa E_0)}\leq CK_0$. Applying \eqref{main3} to the first step and recalling \eqref{convergence1} we therefore obtain
\begin{equation}\label{convergence2}
\int_0^{T_0}\int_{\pa F_0}\big|\pa_t\nabla_{\pa F_0}\psi^{(h)}\big|^2\,d\H^2\,dt\leq C(K,T_0).
\end{equation}
Moreover, by Remark~\ref{utile}, Lemma~\ref{max} and \eqref{hh}, we have
\[
\begin{split}
\|\psi_{E_{i+1}^{(h)}}-\psi_{E_i^{(h)}}\|_{H^1(\pa F_0)}^2
&\leq C\|\nabla_{\pa F_0}(\psi_{E_{i+1}^{(h)}}-\psi_{E_i^{(h)}})\|_{L^2(\pa F_0)}^2+C\|\psi_{E_{i+1}^{(h)}}-\psi_{E_i^{(h)}}\|_{H^{-\frac12}(\pa F_0)}^2\\
&\leq C\|\nabla_{\pa F_0}(\psi_{E_{i+1}^{(h)}}-\psi_{E_i^{(h)}})\|_{L^2(\pa F_0)}^2+C(K)h^2.
\end{split}
\]
Since $\psi^{(h)}$ is affine on each time interval of length $h$, dividing this inequality by $h^2$, integrating in time and using \eqref{convergence2}, we obtain
\begin{equation}\label{convergence3}
\begin{split}
\int_{0}^{T_0}\|\pa_t\psi^{(h)}\|_{H^1(\pa F_0)}^2\,dt
&\leq C\int_{0}^{T_0}\|\pa_t\nabla_{\pa F_0}\psi^{(h)}\|_{L^2(\pa F_0)}^2\,dt+C(K)T_0\\
&\leq C(K,T_0)
\end{split}
\end{equation}
for $h$ small enough,
so that the functions $\psi^{(h)}$ are  bounded in $H^1(0,T_0;H^1(\pa F_0))$.
Therefore, up to a not relabelled subsequence, we may assume that $\psi^{(h)}\wto\psi$ in $H^1(0,T_0;H^1(\pa F_0))$. In turn this implies that $\psi^{(h)}(\cdot,t)\to\psi(\cdot,t)$ in $L^2(\pa F_0)$ for all $t$ and thus, taking into account \eqref{convergence1.5},
\begin{equation}\label{convergence4}
\psi^{(h)}(\cdot,t)\to\psi(\cdot,t)\qquad\text{in $H^s(\pa F_0)$ for all $s<\tfrac52$ and all $t\in(0,T_0)$.}
\end{equation}
Moreover, \eqref{convergence3} also implies, up to extracting a further subsequence,
$$
h\,\pa_t\psi^{(h)}\to0\qquad\text{a.e. in $\pa F_0\times(0,T_0)$.}
$$

For $t\in[ih,(i+1)h)$, set
\[
\bar\psi^{(h)}(\cdot,t):=\psi_{E_{i+1}^{(h)}}.
\]
By \eqref{convergence1}, the zero average of $U_{i+1}^{(h)}$ and \eqref{main2}, the functions $\widetilde U_{t+h}^{(h)}:=U_{t+h}^{(h)}+\lambda_{t+h}^{(h)}$ are bounded in $L^\infty(0,T_0;H^1(\T^3))$. Thus, up to a not relabelled subsequence,
\[
\widetilde U_{\cdot+h}^{(h)} \overset{*}{\wto} U\qquad\text{in $L^\infty(0,T_0;H^1(\T^3))$.}
\]
We now fix $f\in C^1(\T^3)$ and $\eta\in C_c^1(0,T_0)$. For $t\in[ih,(i+1)h)$, we have $U_{t+h}^{(h)}=U_{i+1}^{(h)}$ and
\[
\psi_{E_i^{(h)}}+\tau(\psi_{E_{i+1}^{(h)}}-\psi_{E_i^{(h)}})=\bar\psi^{(h)}-(1-\tau)h\,\pa_t\psi^{(h)}.
\]
Therefore, using \eqref{eq:potential2} and integrating along the normal segments, we obtain
\beq\label{convergence5}
\begin{split}
&-\int_0^{T_0}\eta(t)\int_{\T^3}\nabla U_{t+h}^{(h)}\cdot\nabla f\,dx\,dt\\
&\quad=\int_0^{T_0}\eta(t)\int_{\pa F_0}\int_0^1\pa_t\psi^{(h)}f\big(x+(\bar\psi^{(h)}-(1-\tau)h\,\pa_t\psi^{(h)})\nu_{F_0}\big)\\
&\hspace{4cm}\cdot J_0\big(x,\bar\psi^{(h)}-(1-\tau)h\,\pa_t\psi^{(h)}\big)\,d\tau\,d\H^2\,dt.
\end{split}
\eeq
The estimate preceding \eqref{convergence3}, together with \eqref{convergence1} and the application of \eqref{main3} to the first step, gives
\[
\|\psi_{E_{i+1}^{(h)}}-\psi_{E_i^{(h)}}\|_{H^1(\pa F_0)}^2\leq C\|\nabla_{\pa F_0}(\psi_{E_{i+1}^{(h)}}-\psi_{E_i^{(h)}})\|_{L^2(\pa F_0)}^2+Ch^2\leq Ch
\]
for every $i\geq0$ with $ih\leq T_0$. Since $\psi^{(h)}$ is affine on $[ih,(i+1)h]$, for $t\in[ih,(i+1)h)$ we have
\[
\bar\psi^{(h)}(\cdot,t)-\psi^{(h)}(\cdot,t)=\frac{(i+1)h-t}{h}(\psi_{E_{i+1}^{(h)}}-\psi_{E_i^{(h)}}),
\]
and therefore
\[
\sup_{t\in(0,T_0)}\|\bar\psi^{(h)}(\cdot,t)-\psi^{(h)}(\cdot,t)\|_{H^1(\pa F_0)}\leq C\sqrt h.
\]
The same bound holds for $\|\psi^{(h)}(\cdot,t)-\psi_{E_i^{(h)}}\|_{H^1(\pa F_0)}$. By interpolation, using the uniform $H^{\frac52}$ bounds and \eqref{convergence4}, we conclude that, for every fixed $t\in(0,T_0)$ and $i=\lfloor t/h\rfloor$, both $\psi_{E_i^{(h)}}$ and $\psi_{E_{i+1}^{(h)}}$ converge to $\psi(\cdot,t)$ in $H^s(\pa F_0)$ for every $s<\frac52$. Choosing $2<s<\frac52$, we also obtain convergence in $C^1(\pa F_0)$. Passing to the limit in \eqref{convergence5}, we obtain
\[
-\int_0^{T_0}\eta(t)\int_{\T^3}\nabla U_t\cdot\nabla f\,dx\,dt=\int_0^{T_0}\eta(t)\int_{\pa F_0}\pa_t\psi\,f(x+\psi\nu_{F_0})J_0(x,\psi)\,d\H^2\,dt,
\]
which gives \eqref{convergence0.5} for a.e. $t$ for $f \in C^1$. The general case follows by approximation. 
\par

For every smooth vector field $X$ and every test function $\eta$ as above, \eqref{eq:Euler-Lagr2} gives
$$
\int_0^{T_0}\eta(t)\int_{\pa E^{(h)}_{t+h}} {\rm div}_{\pa E^{(h)}_{t+h}} X\,d\H^2dt=\int_0^{T_0}\eta(t)\int_{E^{(h)}_{t+h}}{\rm div}(\widetilde U^{(h)}_{t+h} X)\,dxdt.
$$
From this equation, using the strong convergence \eqref{convergence4} and the fact that $\nabla \widetilde U^{(h)}_{\cdot+h}\to \nabla U$ weakly* in $L^\infty((0,T_0);L^2(\T^3))$ we can pass to the limit to get
$$
\int_0^{T_0}\eta(t)\int_{\pa E_t} {\rm div}_{\pa E_t} X\,d\H^2dt=\int_0^{T_0}\eta(t)\int_{E_t}{\rm div}(U_t X)\,dxdt,
$$
from which we deduce that $U_t=H_{E_t}$ on $\pa E_t$ for a.e. $t$. Notice that, since  $\bar\psi^{(h)}(\cdot,t)\wto\psi(\cdot,t)$ in $H^{\frac52}(\pa F_0)$ for all $t\in(0,T_0)$ we
have that $H_{E^{(h)}_{t+h}}(\cdot+\bar\psi^{(h)}(\cdot,t)\nu_{F_0}(\cdot)) \to H_{E_t}(\cdot+\psi(\cdot,t)\nu_{F_0}(\cdot))$ weakly in $H^{\frac12}(\pa F_0)$ and strongly in $L^2(\pa F_0)$. Thus for a.e. $t\in(0,T_0)$ we have
\beq\label{convergence5.5}
\widetilde U^{(h)}_{t+h}(\cdot+\bar\psi^{(h)}(\cdot,t)\nu_{F_0}(\cdot)) \to U_t(\cdot+\psi(\cdot,t)\nu_{F_0}(\cdot))\,\,\,\text{weakly in $H^{\frac12}(\pa F_0)$, strongly in $L^2(\pa F_0)$.}
\eeq
\par

To conclude we observe that we may repeat the argument used in \eqref{convergence5} by replacing $f$ with $U^{(h)}_{t+h}$ and taking $\eta\equiv1$, thus getting:
\begin{multline}\label{convergence6}
-\int_0^{T_0}\|\nabla U^{(h)}_{t+h}\|_{L^2(\T^3)}^2\,dt\\
=\int_0^{T_0}\int_{\pa F_0}\int_0^1\pa_t\psi^{(h)}\widetilde U^{(h)}_{t+h}\big(x+(\bar\psi^{(h)}-(1-\tau)h\,\pa_t\psi^{(h)})\nu_{F_0}\big)\\
\cdot J_0\big(x,\bar\psi^{(h)}-(1-\tau)h\,\pa_t\psi^{(h)}\big)\,d\tau\,d\H^2\,dt.
\end{multline}
We now split, setting $J^{(h)}(x,t,\tau)=J_0(x,\bar\psi^{(h)}(x,t)-(1-\tau)h\,\pa_t\psi^{(h)}(x,t))$,
\beq\label{convergence7}
\begin{split}
&-\int_0^{T_0}\|\nabla U^{(h)}_{t+h}\|_{L^2(\T^3)}^2\,dt\\
&=\int_0^{T_0}\int_{\pa F_0}\int_0^1\pa_t\psi^{(h)}\Big[\widetilde U^{(h)}_{t+h}\big(x+(\bar\psi^{(h)}-(1-\tau)h\,\pa_t\psi^{(h)})\nu_{F_0}\big)\\
&\hspace{4cm}-\widetilde U^{(h)}_{t+h}(x+\bar\psi^{(h)}\nu_{F_0})\Big]J^{(h)}(x,t,\tau)\,d\tau\,d\H^2\,dt\\
&\quad+\int_0^{T_0}\int_{\pa F_0}\int_0^1\pa_t\psi^{(h)}\big[\widetilde U^{(h)}_{t+h}(x+\bar\psi^{(h)}\nu_{F_0})-U_t(x+\psi\nu_{F_0})\big]J^{(h)}(x,t,\tau)\,d\tau\,d\H^2\,dt\\
&\quad+\int_0^{T_0}\int_{\pa F_0}\int_0^1\pa_t\psi^{(h)}U_t(x+\psi\nu_{F_0})J^{(h)}(x,t,\tau)\,d\tau\,d\H^2\,dt=A_h+B_h+C_h.
\end{split}
\eeq
The term $A_h$, up to its sign and a factor $\tfrac1h$, is the time integral of the remainder $R_F$ defined in \eqref{eq:error-term1}, with $E=E_i^{(h)}$, $F=E_{i+1}^{(h)}$ and $\Psi=h\pa_t\psi^{(h)}$ on $[ih,(i+1)h)$. The estimates leading to \eqref{tredieci} also bound $|R_F|$, and therefore give, with $\eps=1$,
\[
|A_h|\leq Ch\int_0^{T_0}\Big(\|\pa_t\nabla_{\pa F_0}\psi^{(h)}\|_{L^2(\pa F_0)}^2+\|\pa_t\psi^{(h)}\|_{H^{-\frac12}(\pa F_0)}^2\Big)\,dt,
\]
for a constant $C$ independent of $h$ and thus, thanks to \eqref{convergence2} and \eqref{convergence3},
\par

\beq\label{convergence8}
\lim_{h\to 0}A_h=0.
\eeq
Notice that from \eqref{convergence3}, the strong $L^2$ convergence of the pulled-back traces of $\widetilde U^{(h)}_{t+h}$ in \eqref{convergence5.5} and the uniform bounds on $\nabla U^{(h)}_{t+h}$ (see \eqref{convergence1}), we immediately get
$$
\lim_{h\to 0}B_h=0.
$$
From this equality, recalling \eqref{convergence8}, \eqref{convergence7} and \eqref{convergence6}, we conclude that
$$
\lim_{h\to 0}\int_0^{T_0}\|\nabla U^{(h)}_{t+h}\|^2_{L^2(\T^3)}\,dt=-\int_0^{T_0}\int_{\pa F_0} \pa_t\psi\, U_t(x+\psi\nu_{F_0})\,J_0(x,\psi) d\H^2dt=\int_0^{T_0}\|\nabla U_t\|^2_{L^2(\T^3)}\,dt,
$$
where, to get  the first equality, we used the weak convergence in $L^2(0,T_0;L^2(\pa F_0))$ of $\pa_t\psi^{(h)}$ to $\pa_t\psi$ and the strong convergence of the Jacobians. The weak convergence of $\nabla U^{(h)}_{\cdot+h}$ to $\nabla U$ and the convergence of the norms give strong convergence in $L^2(0,T_0;L^2(\T^3))$. Hence, up to a further subsequence, $\nabla U^{(h)}_{t+h}\to\nabla U_t$ strongly in $L^2(\T^3)$ for a.e. $t$. Therefore, using also \eqref{convergence5.5},  we have  
$$
\widetilde U^{(h)}_{t+h}(\cdot+\psi(\cdot,t)\nu_{F_0})\to U_t(\cdot+\psi(\cdot,t)\nu_{F_0})\,\,\,\text{ in $H^{\frac12}(\pa F_0)$}.
$$

We claim that  for a.e. $t$ we have
\beq\label{convergence10}
\widetilde U^{(h)}_{t+h}(\cdot+\bar\psi^{(h)}(\cdot,t)\nu_{F_0}) \to U_t(\cdot+\psi(\cdot,t)\nu_{F_0}) \,\,\,\text{ in $H^{\frac12}(\pa F_0)$}.
\eeq
Indeed this convergence follows by extending the maps $x  \mapsto x+\bar\psi^{(h)}(x,t)\nu_{F_0}$ and $x  \mapsto x+\psi(x,t)\nu_{F_0}$ to maps $\Phi_t^{(h)}, \Phi_t$ defined in the whole torus such that  
$\Phi_t^{(h)} \to \Phi_t$ a.e. $t$ in $C^1$ as $h \to 0$. Then it follows from the strong $L^2$-convergence of  $\nabla U^{(h)}_{t+h}\to\nabla U_t$ that $\nabla U^{(h)}_{t+h} \circ \Phi_t^{(h)}  \to \nabla U_t\circ \Phi_t$ in $L^2(\T^3)$ a.e. $t$. 
Hence, \eqref{convergence10} follows from the trace theorem. 

By \eqref{convergence10} and the trace identities, for a.e. $t\in(0,T_0)$ we have 
$$
\widetilde U^{(h)}_{t+h}(\cdot+\bar\psi^{(h)}(\cdot,t)\nu_{F_0})\to U_t(\cdot+\psi(\cdot,t)\nu_{F_0})\,\,\,\text{ in $H^{\frac12}(\pa F_0)$},
$$
which in turn gives that for a.e. $t\in(0,T_0)$
$$
H_{E^{(h)}_{t+h}}(\cdot+\bar\psi^{(h)}(\cdot,t)\nu_{F_0})\to H_{E_t}(\cdot+\psi(\cdot,t)\nu_{F_0})\,\,\,\text{ in $H^{\frac12}(\pa F_0)$}.
$$
\par

The convergence of the mean curvatures yields $\bar\psi^{(h)}(\cdot,t)\to\psi(\cdot,t)$ in $H^{\frac52}(\pa F_0)$ for a.e. $t$. By the uniform $H^{\frac52}$ bound and dominated convergence, this also holds strongly in $L^2(0,T_0;H^{\frac52}(\pa F_0))$. Extend $\bar\psi^{(h)}$ and $\psi$ to negative times by $\psi_{E_0}$. Translation continuity in $L^2$ then gives $\bar\psi^{(h)}(\cdot,t-h)\to\psi$ in the same space. Since $\psi^{(h)}(\cdot,t)$ is a convex combination of $\bar\psi^{(h)}(\cdot,t-h)$ and $\bar\psi^{(h)}(\cdot,t)$, it follows that $\psi^{(h)}\to\psi$ strongly in $L^2(0,T_0;H^{\frac52}(\pa F_0))$ and, up to a further subsequence, in $H^{\frac52}(\pa F_0)$ for a.e. $t$. This proves the second convergence in \eqref{convergence0}.
\par
\end{proof}
\begin{remark}\label{contatzero}
Note that since $\psi\in H^1(0,T_0;H^1(\pa F_0))\cap L^\infty(0,T_0;H^{\frac52}(\pa F_0))$  we have that  $\psi\in  C^0([0,T_0);H^s(\pa F_0))$ for all $s<\tfrac52$.
\end{remark}
\begin{remark}\label{datimobili}
Observe that if in the definition of the discrete-in-time approximation \eqref{defff} we  assume that the initial sets form a family $(E_0^{(h)})_{h>0}$ satisfying  $E^{(h)}_0\in \mathfrak C^1_{\sigma_0/2}(F_0)$, $\psi_{E^{(h)}_0}\wto\psi_{E_0}$ in $H^{\frac52}(\pa F_0)$ and $\|\psi_{E^{(h)}_0}\|_{H^{\frac52}(\pa F_0)} \leq K_0$, then  the same conclusions  of Theorem~\ref{convergence} hold.
\end{remark}

\section{Weak-strong uniqueness for flat flows, proof of Theorem \ref{consistency}}

Throughout this section $\psi\in H^1(0,T_0;H^1(\pa F_0))\cap L^\infty(0,T_0;H^{\frac52}(\pa F_0))$ will denote the weak solution constructed in Theorem~\ref{convergence} and  $E_t$ the flat flow such that $\psi_{E_t}=\psi(\cdot,t)$ for all $t\in[0,T_0)$. We recall that a flat flow solution (which may not be unique) exists for all times. We will  assume that 
\begin{equation} \label{eq:initial-reg-for-E-0}
E_0\in  \mathfrak C^1_{\sigma_0/2}(F_0) \qquad \text{and} \qquad \|\psi_{E_0}\|_{C^{2,\alpha'}(\pa F_0)} \leq M  \quad \text{for } \,\alpha' > \frac12, 
\end{equation}
where $\sigma_0$ is as in Theorem~\ref{convergence}. We recall that, thanks to \cite[Theorem~4]{ES1}, under the above assumptions on $E_0$ there exists a unique   classical solution $F_t$ starting from $E_0$  in $C^\infty(0,T;C^\infty)\cap C^0([0,T);C^{2,\alpha})$ for some $T>0$ and for $\frac12 < \alpha < \alpha'$. In particular, for a possibly shorter time  $T'$ the boundary of $F_t$   can be represented as the normal graph of a function $\varphi$ over $\partial F_0$ and $\varphi\in C^\infty(0,T';C^\infty(\pa F_0))\cap C^0([0,T');C^{2,\alpha}(\pa F_0))$ for all $\frac12 <\alpha <\alpha' <1$. We also denote by $U_\psi$ and $U_\varphi$ the potentials corresponding to the solutions $\psi$ and $\varphi$.

The following result is a rephrasing of   \cite[Theorem~4]{ES1} to the periodic setting (see also \cite[Theorem 3.3]{AFJM}).

\begin{theorem}\label{th:EN} Let $\frac12 <\alpha <\alpha' <1$, $M>0$ and $E_0 \in \mathfrak C^1_{\sigma_0}(F_0)$ such that $\|\psi_{E_0}\|_{C^{2,\alpha'}(\pa F_0)}\leq M$, where $F_0$ is a smooth reference set. Then, there exists  a unique solution $F_t$ of the classical Mullins-Sekerka flow starting from $E_0$ defined in $[0,T)$ for some $T>0$. Moreover, there exists $0< T_M< T$ depending only on $\alpha', \alpha, M$ and $F_0$ such that $\pa F_t$ is the normal graph of a function $\varphi\in C^\infty\big((0,T_M];C^\infty(\pa F_0)\big)\cap C^0\big([0,T_M];C^{2,\alpha}(\pa F_0)\big)$, with $\|\varphi(\cdot,t)\|_{C^{2,\alpha}(\pa F_0)}\leq CM$ for all $t\in[0,T_M]$.
\end{theorem}
We remark that the assumption on $C^{2,\alpha'}$-regularity for $\alpha < \alpha'$ is needed because  \cite[Theorem 4]{ES1} is stated in terms of the 'little H\"older space' $h^{2,\alpha}$, which is the closure of smooth functions with respect to the $C^{2,\alpha}$-norm and does not  in general agree with  $C^{2,\alpha}(\pa F_0)$.

The aim of this section is to show the consistency result in Theorem \ref{consistency}. In order to prove this we need a short-time version of the consistency property.
 
 \begin{proposition}\label{wsu}
Let $F_0 \subset \T^3$ be a smooth set and assume $E_0$ satisfies \eqref{eq:initial-reg-for-E-0}. When    $\sigma_0$ is small enough, there exists $\widetilde T>0$,  depending on $F_0, M,\alpha', \sigma_0$ such that  $\psi(\cdot,t)=\varphi(\cdot,t)$ for all $t\in[0,\widetilde T)$.
\end{proposition}
 
We begin by observing that for the classical solution $F_t$ starting from $E_0$, which satisfies \eqref{eq:initial-reg-for-E-0},  it holds $\varphi \in H^1(0,T_M;H^1(\pa F_0))$. This is perhaps well known but we give the proof as we did not find the result in the literature. 

\begin{lemma}
\label{lem:akka-uno-classical}
Let $F_0\subset \T^3$ be a smooth set and assume that $E_0$ satisfies \eqref{eq:initial-reg-for-E-0}. Let $F_t$ be the classical Mullins-Sekerka flow starting from $E_0$ , with boundary parametrized by the height function  $\varphi(\cdot, t): \pa F_0 \to \R$ for all $t \in [0,T_M]$. Then $\varphi \in  H^1(0,T_M;H^1(\pa F_0))$, i.e., 
\[
\int_0^{T_M} \| \partial_t \varphi(\cdot, t)\|_{H^1(\pa F_0)}^2 \, dt \leq C. 
\]
\end{lemma}
\begin{proof}
Let us denote the associated potentials by $U_t \in H^1(\T^3)$ and the normal velocity by $V_t$ which satisfy \eqref{eq:mullins}. By Theorem \ref{th:EN}  it holds  $\|\varphi(\cdot, t)\|_{C^{2,\alpha}(\pa F_0)} \leq CM$ for all $t \in [0,T_M]$. 
Therefore it is enough to prove
\begin{equation}
\label{eq:akka-uno-1}
\int_0^{T_M} \|V_t\|_{H^1(\pa F_t)}^2 \, dt \leq C. 
\end{equation}

We denote $U_t^+ = U_t \lfloor_{\T^3 \setminus {\overline{F_t}}}$ and  $U_t^- = U_t \lfloor_{F_t}$ and  apply   \cite[Lemma 3.5]{AFJM} to deduce
\[
\frac12\frac{d}{dt} \| \nabla U_t\|_{L^2(\T^3)}^2 = - \int_{\pa F_t} (|\nabla_{\pa F_t} V_t|^2  - |B_{F_t}|^2 V_t^2) \, d \H^2 + \frac12 \int_{\pa F_t} (\pa_\nu U_t^+ + \pa_\nu U_t^- )V_t^2 \, d \H^2.
\]
By Lemma \ref{lem:Prop3.6}(i) and H\"older's inequality, we have
\[
\begin{aligned}
\left|\int_{\pa F_t}(\pa_\nu U_t^++\pa_\nu U_t^-)\,V_t^2\,d\H^2\right|
&\leq\bigl(\|\pa_\nu U_t^+\|_{L^3(\pa F_t)}+\|\pa_\nu U_t^-\|_{L^3(\pa F_t)}\bigr)\|V_t\|_{L^3(\pa F_t)}^2\\
&\leq C\|V_t\|_{L^3(\pa F_t)}^3.
\end{aligned}
\]
Therefore, using also the uniform $C^{2,\alpha}$ bounds, we get 
\[
\begin{aligned}
\frac12\frac{d}{dt}\|\nabla U_t\|_{L^2(\T^3)}^2
&\leq-\|\nabla_{\pa F_t}V_t\|_{L^2(\pa F_t)}^2+C\|V_t\|_{L^2(\pa F_t)}^2+C\|V_t\|_{L^3(\pa F_t)}^3\\
&=-\|V_t\|_{H^1(\pa F_t)}^2+(C+1)\|V_t\|_{L^2(\pa F_t)}^2+C\|V_t\|_{L^3(\pa F_t)}^3\\
&\leq-\|V_t\|_{H^1(\pa F_t)}^2+C\bigl(1+\|V_t\|_{L^3(\pa F_t)}^3\bigr).
\end{aligned}
\]
We use the interpolation from \eqref{eq:non-trivial-interpolation2}  for $p=3$ and have 
\[
\|V_t\|_{L^3(\pa F_t)}^3 \leq C \|V_t\|_{H^1(\pa F_t)}^{\frac{5}{3}}\|V_t\|_{H^{-\frac12}(\pa F_t)}^{\frac{4}{3}} \leq \eps  \|V_t\|_{H^1(\pa F_t)}^2 + C_\eps \|V_t\|_{H^{-\frac12}(\pa F_t)}^8. 
\]
Therefore we obtain by choosing $\eps>0$ small enough
\[
{\frac12}\frac{d}{dt} \| \nabla U_t\|_{L^2(\T^3)}^{2} \leq  -  \frac12 \|V_t\|_{H^1(\pa F_t)}^2 +C( 1 + \|V_t\|_{H^{-\frac12}(\pa F_t)}^8).  
\]
The claim  follows from $ \|V_t\|_{H^{-\frac12}(\pa F_t)} \leq C  \| \nabla U_t\|_{L^2(\T^3)} $. Since $\alpha > \frac12$, we have 
\[
\| \nabla U_t\|_{L^2(\T^3)} \leq C \|U_t\|_{H^{\frac12}(\pa F_t)} = C\| H_{F_t}\|_{H^{\frac12}(\pa F_t)} \leq C{\bigl(1+\|\varphi(\cdot, t)\|_{C^{2,\alpha}(\pa F_0)}\bigr)} \leq C,
\]
where the constant $C$ depends on $F_0$ and $M$. Integrating the differential inequality in time gives \eqref{eq:akka-uno-1}. 
\end{proof}

We proceed  with the following preliminary lemma.
We first introduce the diffeomorphisms that we will use to compare the potentials related to the weak solution and the classical one. As in the proof of Lemma~\ref{lm:vesa}, we fix a tubular neighbourhood of $\pa F_0$ of width $\rho$ and a function $\eta\in C_c^\infty((-\rho,\rho))$, with $\eta=1$ near zero. For a height function $\theta\in C^1(\pa F_0)$ with $\|\theta\|_{C^1}\leq\sigma_0$, we set
\beq \label{def:Theta}
\Theta_\theta\bigl(x+r\nu_{F_0}(x)\bigr):=x+\bigl(r+\eta(r)\theta(x)\bigr)\nu_{F_0}(x),\qquad x\in\pa F_0,\quad |r|<\rho,
\eeq
and let $\Theta_\theta$ be the identity outside the tube. For $\sigma_0$ small enough, $\Theta_\theta$ is a $C^1$ diffeomorphism of $\T^3$, with uniform bounds on $D \Theta_\theta$ and its inverse. Note that, for $\theta=\psi(\cdot,t)$ and $\theta=\varphi(\cdot,t)$, these are the maps denoted by $\Theta_{E_t}$ and $\Theta_{F_t}$ in the proof of Lemma~\ref{lm:vesa}. We also set
\[
A_\theta:=\det(D\Theta_\theta)(D\Theta_\theta)^{-1}(D\Theta_\theta)^{-T}.
\]

\begin{lemma}
\label{lem:simplelemma}  
Let $E_0\subset\T^3$ satisfy  \eqref{eq:initial-reg-for-E-0},  let  $\psi(\cdot,t)$ and $\varphi(\cdot,t)$ be the graph functions as above and denote $w(\cdot, t) = \psi(\cdot,t) - \varphi(\cdot,t)$.
After reducing $T_M$ if necessary, we assume that $F_t\in\mathfrak C^1_{\sigma_0}(F_0)$ for $t\in[0,T_0\land T_M]$. With the diffeomorphisms defined above, we set
\[
\widehat U_\theta:=U_\theta\circ\Theta_\theta\quad(\theta=\psi,\varphi),\qquad v:=\widehat U_\psi-\widehat U_\varphi,\qquad\D(t):=\|\nabla v\|_{L^2(\T^3)}^2.
\]
Then, there exists  $C>0$ depending only {on} $F_0, M, \alpha'$ and $\sigma_0$  such   that
for a.e.  $t\in(0,T_0\land T_M)$ (where $T_M$ is as in Theorem~\ref{th:EN}) it holds 
\beq\label{simple2}
\|\pa_t w(\cdot,t)\|_{H^{-\frac12}(\pa F_0)}\leq C\D(t)^{\frac12}+C\bigl(1+\|\pa_t\varphi(\cdot,t)\|_{H^1(\pa F_0)}\bigr)\|w(\cdot,t)\|_{H^1(\pa F_0)},
\eeq
when $\sigma_0$ is small enough. Moreover, for every $\eps>0$ there is $C_\eps \geq1$ such that 
\beq\label{simple1}
\int_{\pa F_0} v\,\pa_t w\,d\H^2\leq-\frac12\D(t)+ \eps \|v\|_{H^1(\T^3)}^2+C_\eps\bigl(1+\|\pa_t\varphi(\cdot,t)\|_{H^1(\pa F_0)}^2\bigr)\|w(\cdot,t)\|_{H^1(\pa F_0)}^2
\eeq
when $\sigma_0$ is small enough (depending also on $\eps$). 
\end{lemma}

\begin{proof}
Denote $x_\varphi = x + \varphi \nu_{F_0}$, $x_\psi = x + \psi \nu_{F_0}$ and  $w =  \psi - \varphi$.
We fix $t\in(0,T_0\land T_M)$ such that \eqref{convergence0.5} holds and $\psi(\cdot,t)\in H^{5/2}(\pa F_0)$, which is the case for almost every $t$ by Theorem~\ref{convergence}. We omit the time variable. Throughout the proof, all Sobolev, Lebesgue and H\"older norms are taken on $\pa F_0$, unless another domain is explicitly indicated.

We now test \eqref{convergence0.5}, and the corresponding equation for the classical flow, with $\tilde g\circ\Theta_\psi^{-1}$ and $\tilde g\circ\Theta_\varphi^{-1}$, respectively, for $\tilde g\in H^1(\T^3)$. By a change of variables we obtain
\[
\begin{split}
\int_{\pa F_0}\tilde g J_\psi\pa_t\psi\,d\H^2&=-\int_{\T^3}A_\psi\nabla\widehat U_\psi\cdot\nabla\tilde g\,dx,\\
\int_{\pa F_0}\tilde g J_\varphi\pa_t\varphi\,d\H^2&=-\int_{\T^3}A_\varphi\nabla\widehat U_\varphi\cdot\nabla\tilde g\,dx.
\end{split}
\]
 Subtracting the two equations, we find
\begin{equation}\label{eq:simple-v1}
\begin{split}
\int_{\pa F_0}\tilde g\pa_t w\,d\H^2
&=-\int_{\T^3}A_\psi\nabla v\cdot\nabla\tilde g\,dx+\int_{\pa F_0}\tilde g(1-J_\psi)\pa_t w\,d\H^2\\
&\quad+\int_{\pa F_0}\tilde g(J_\varphi-J_\psi)\pa_t\varphi\,d\H^2-\int_{\T^3}(A_\psi-A_\varphi)\nabla\widehat U_\varphi\cdot\nabla\tilde g\,dx\\
&=:I+R_1+R_2+R_3.
\end{split}
\end{equation}

We begin by estimating $R_1$ and $R_2$. Using the fact that $\|1-J_\psi\|_{C^1}<C\sigma_0$, Lemma \ref{lem:products} (iv) gives
\beq\label{eq:simple-R1}
|R_1|\leq\|\tilde g(1-J_\psi)\|_{H^{1/2}}\|\pa_t w\|_{H^{-1/2}}\leq C\sigma_0\|\pa_t w\|_{H^{-1/2}}\|\tilde g\|_{H^1(\T^3)}.
\eeq
On the other hand we have by the Sobolev embedding and by the  trace theorem 
\beq\label{eq:simple-R2}
|R_2|\leq C\|\tilde g\|_{L^3}\|w\|_{L^3}\|\pa_t\varphi\|_{L^3}\leq C\|\pa_t\varphi\|_{H^1}\|w\|_{H^1}\|\tilde g\|_{H^1(\T^3)}.
\eeq
We estimate $R_3$ first as 
\[
|R_3|\leq\|(A_\psi-A_\varphi)\nabla\widehat U_\varphi\|_{L^2(\T^3)}\|\nabla\tilde g\|_{L^2(\T^3)}.
\]
As in the proof of Proposition~\ref{mainestimate}, we write points in the tubular neighbourhood as $x+\rho\nu_{F_0}(x)$. The definition of $\Theta_\theta$ and differentiation with respect to $\rho$ and tangentially with respect to $x$ give
\[
\begin{split}
(\Theta_\psi-\Theta_\varphi)(x+\rho\nu_{F_0}(x))&=\eta(\rho)w(x)\nu_{F_0}(x),\\
\pa_\rho\bigl[(\Theta_\psi-\Theta_\varphi)(x+\rho\nu_{F_0}(x))\bigr]&=\eta'(\rho)w(x)\nu_{F_0}(x),\\
D_{\pa F_0}\bigl[(\Theta_\psi-\Theta_\varphi)(x+\rho\nu_{F_0}(x))\bigr]&=\eta(\rho)\bigl(\nu_{F_0}\otimes\nabla_{\pa F_0}w+wB_{F_0}\bigr),
\end{split}
\]
where $B_{F_0}=D_{\pa F_0}\nu_{F_0}$. Recalling also the uniform bounds on $D\Theta_\theta$ and its inverse from Lemma~\ref{lm:vesa}, we obtain
\[
\begin{split}
|(A_\psi-A_\varphi)(x+\rho\nu_{F_0}(x))|&\leq C|(D\Theta_\psi-D\Theta_\varphi)(x+\rho\nu_{F_0}(x))|\\
&\leq C\bigl(|w(x)|+|\nabla_{\pa F_0}w(x)|\bigr).
\end{split}
\]
We may therefore  write 
\beq\label{eq:simple-R3}
\|(A_\psi-A_\varphi)\nabla\widehat U_\varphi\|_{L^2(\T^3)}^2 \leq C \int_{\pa F_0} \big(w^2(x) + |\nabla_{\pa F_0}w(x)|^2\big) \int_{-r}^r |\nabla\widehat U_\varphi (x+ \rho \nu_{F_0}(x))|^2\, d \rho \, d\H^2(x)
\eeq

We claim that 
\beq\label{eq:simple-R4}
 |\nabla\widehat U_\varphi (x+ \rho \nu_{F_0}(x))| \leq C |\rho|^{\alpha-1}. 
\eeq
Indeed, denote $z_\rho =  \Theta_\varphi(x+ \rho \nu_{F_0}(x))$ and assume without loss of generality that  $\rho>0$. Then $\text{dist}(z_\rho, \pa F_t) \geq \rho/2$.  Since the height-function $\varphi$ of $F_t$ is $C^{2,\alpha}$-regular and $U_\varphi$ is the harmonic extension of $H_{F_t}$, we deduce by elliptic regularity (as discussed in Section 2) that $\|U_\varphi\|_{C^{\alpha}(\T^3 \setminus  F_t)} \leq C$. Then by the divergence theorem,   the mean value principle and by the H\"older continuity  
\[
\begin{split}
|\nabla U_\varphi(z_\rho) | &= \big| \fint_{B_{\rho/2}(z_\rho)}\nabla U_\varphi \, dx  \big| \leq \frac{C}{\rho}  \big| \fint_{\partial B_{\rho/2}(z_\rho)} \big(U_\varphi(x) - U_\varphi(z_\rho)\big)\nu(x)  \, d \H^2(x)  \big|\\
&\leq \frac{C}{\rho}  \fint_{\partial B_{\rho/2}(z_\rho)} \rho^\alpha   \, d \H^2(x)  \leq C \rho^{\alpha-1}. 
\end{split}
\]
By the regularity of $\Theta_\varphi$ we then have \eqref{eq:simple-R4}. 

Using \eqref{eq:simple-R3}, \eqref{eq:simple-R4} and the fact that $\alpha > \frac12$  we obtain
\[
\|(A_\psi-A_\varphi)\nabla\widehat U_\varphi\|_{L^2(\T^3)}^2 \leq C \int_{\pa F_0} \big(w^2(x) + |\nabla_{\pa F_0}w(x)|^2\big) \int_{-r}^r |\rho|^{2\alpha -2}\, d \rho \, d\H^2(x) \leq C \|w\|_{H^1}^2. 
\]
Therefore we finally may estimate 
\beq\label{eq:simple-R5}
|R_3|\leq C  \|w\|_{H^1}\|\tilde g\|_{H^1(\T^3)}.
\eeq

To prove \eqref{simple2}, we fix $g\in H^{1/2}(\pa F_0)$ and choose an extension $\tilde g\in H^1(\T^3)$ with trace $g$ and $\|\tilde g\|_{H^1(\T^3)}\leq C\|g\|_{H^{1/2}}$. We also have $|I|\leq C\D(t)^{1/2}\|\tilde g\|_{H^1(\T^3)}$. Using \eqref{eq:simple-R1}, \eqref{eq:simple-R2} and \eqref{eq:simple-R5}, and taking the supremum over $\|g\|_{H^{1/2}}\leq1$ in \eqref{eq:simple-v1}, we obtain 
\[
\|\pa_t w(\cdot,t)\|_{H^{-\frac12}(\pa F_0)}\leq C\D(t)^{\frac12} + C\sigma_0\|\pa_t w\|_{H^{-1/2}} +C\bigl(1+\|\pa_t\varphi(\cdot,t)\|_{H^1(\pa F_0)}\bigr)\|w(\cdot,t)\|_{H^1(\pa F_0)}.  
\]
When $\sigma_0$ is small enough,  we may  absorb the middle term into the left-hand side and obtain \eqref{simple2}.

For the second inequality \eqref{simple1}, we take $\tilde g=v$ in \eqref{eq:simple-v1} and observe that since $\|A_\theta-I_3\|_{L^\infty(\T^3)}\leq C\|\theta\|_{C^1}\leq C\sigma_0$, we have 
\beq\label{eq:simple-ellipticity}
-I= \int_{\T^3}A_\psi\nabla v\cdot\nabla v\,dx\geq(1-C\sigma_0)\|\nabla v\|_{L^2(\T^3)}^2=(1-C\sigma_0)\D(t) \geq \frac12 \D(t).
\eeq
Combining  \eqref{eq:simple-v1}  with \eqref{simple2},  \eqref{eq:simple-R1}, \eqref{eq:simple-R2}, \eqref{eq:simple-R5} and \eqref{eq:simple-ellipticity} together with Young's inequality  imply \eqref{simple1}.
\end{proof}

We can now prove Proposition~\ref{wsu}. 

\begin{proof}[\textbf{Proof of Proposition~\ref{wsu}}]
We begin by recalling that  by Theorem \ref{th:EN} and Lemma \ref{lem:akka-uno-classical}  the height function for the classical flow satisfies $\|\varphi(\cdot, t)\|_{C^{2,\alpha}(\pa F_0)}\leq CM$ for all $t \in [0,T_0\land T_M]$ and  $\pa_t \varphi \in L^2(0,T_0\land T_M;H^1(\pa F_0))$. 
We write $w=\psi-\varphi$ and use the notation $v$ and $\D$ introduced in Lemma~\ref{lem:simplelemma}. Throughout the proof, norms without an indicated domain are taken on $\pa F_0$. We set
\[
\mathcal E(t):=\frac12\|w(\cdot,t)\|_{H^1}^2.
\]
 Since $\mathcal E(0)=0$ and $\pa_t\varphi\in L^2(0,T_0\land T_M;H^1(\pa F_0))$, by Gr\"onwall's lemma it will be enough to prove that 
\begin{equation}\label{eq:consistency-1}
\frac{d}{dt}\mathcal E(t)\leq C\bigl(1+\|\pa_t\varphi(\cdot,t)\|_{H^1}^2\bigr)\mathcal E(t)
\end{equation}
for a.e. $t\in(0,T_0\land T_M)$. Here we are also using that $\mathcal E$ is absolutely continuous since $w\in H^1(0,T_0\land T_M;H^1(\pa F_0))$.

We begin by observing that  for a.e. $t$ it holds 
\beq\label{wsu0}
\frac{d}{dt} \frac12 \int_{\pa F_0} |\nabla_{\pa F_0} w(\cdot, t)|^2 \, d \H^2 = \int_{\pa F_0}\nabla_{\pa F_0} w\cdot\nabla_{\pa F_0}\pa_tw\, d \H^2= - \int_{\pa F_0}  \Delta_{\pa F_0} w \, \pa_t w \, d \H^2. 
\eeq
We   expand the mean curvature as in \eqref{meancurv}  and use the diffeomorphisms $\Theta_\psi$ and $\Theta_\varphi$  defined in \eqref{def:Theta}
\[
\begin{split}
&H_{E_t}\big(\Theta_\psi(x) \big)=  H_{E_t}(x + \psi(x,t) \nu_{F_0}) = - \Delta_{\pa F_0} \psi(x) +H_{F_0}(x)+R_\psi(x)\\
&H_{F_t} \big(\Theta_\varphi(x)\big) = H_{F_t}(x + \varphi(x,t) \nu_{F_0}) = - \Delta_{\pa F_0}\varphi(x) +H_{F_0}(x)+R_\varphi(x)
\end{split}
\]
for $x \in \pa F_0$,  where 
\beq\label{wsu1}
R_\varphi=\langle A_0(x, \varphi, \nabla_{\pa F_0} \varphi ),   \nabla^2_{\pa F_0} \varphi\rangle   + a_0(x, \varphi,\nabla_{\pa F_0} \varphi)
\eeq
 for some smooth functions $A_0,a_0$ such that $A_0(x,0,0)=a_0(x,0,0)=0$. (We have absorbed the minus sign in $A_0$ and $a_0$.) The same formula holds for $R_\psi$.
Using the notation of Lemma~\ref{lem:simplelemma}, we obtain   
\beq\label{wsu2}
\begin{split}
- \Delta_{\pa F_0} w  &=  H_{E_t}\circ \Theta_\psi - H_{F_t}\circ \Theta_\varphi +R_\varphi - R_\psi =  \hat U_\psi - \hat U_\varphi +R_\varphi - R_\psi \\
&= v + R_\varphi - R_\psi.  
\end{split}
\eeq
By  the above and \eqref{wsu0}  we may write
\beq\label{wsu3}
\frac{d}{dt}\frac12\|\nabla_{\pa F_0}w\|_{L^2}^2= \int_{\pa F_0}v\pa_t w\,d\H^2+\int_{\pa F_0}(R_\varphi-R_\psi)\pa_t w\,d\H^2.
\eeq
By \eqref{simple1} in Lemma~\ref{lem:simplelemma}, the first term satisfies
\beq\label{wsu4}
\int_{\pa F_0}v\pa_t w\,d\H^2  \leq -\frac12\D(t) + \eps \|v\|_{H^1(\T^3)}^2 +C_\eps \bigl(1+\|\pa_t\varphi(\cdot,t)\|_{H^1(\pa F_0)}^2\bigr)\|w(\cdot,t)\|_{H^1(\pa F_0)}^2. 
\eeq
for a small $\eps$ which will be  chosen later. 

In order to estimate the last term in \eqref{wsu3} we will prove that for any fixed $\eps>0$ there exists $C_\eps\geq 1$ such that 
\beq \label{wsu5}
\|R_\psi-R_\varphi\|_{H^{1/2}} \leq \eps  \|v\|_{H^1(\T^3)} +C_\eps\|w\|_{H^1}, 
\eeq
when $\sigma_0$ is chosen small enough.  We begin by showing that  for any small $\eta>0$ there is $C_\eta \geq 1$ such that 
\beq \label{wsu6}
\|R_\psi-R_\varphi\|_{H^{1/2}} \leq(C\sigma_0^{1/6}+\eta)\|w\|_{H^{5/2}}+C_\eta\|w\|_{H^1}. 
\eeq
We use the formula \eqref{wsu1} and write 
\beq \label{wsu7}
\begin{split}
R_\psi-R_\varphi &=\langle A_0(x,\psi,\nabla_{\pa F_0}\psi),\nabla^2_{\pa F_0}w\rangle\\
&\quad+\langle A_0(x,\psi,\nabla_{\pa F_0}\psi)-A_0(x,\varphi,\nabla_{\pa F_0}\varphi),\nabla^2_{\pa F_0}\varphi\rangle\\
&\quad+\bigl(a_0(x,\psi,\nabla_{\pa F_0}\psi)-a_0(x,\varphi,\nabla_{\pa F_0}\varphi)\bigr).
\end{split}
\eeq

To estimate the first term in \eqref{wsu7}, the smoothness of $A_0$ and the uniform $H^{5/2}$ bound on $\psi$ give a uniform $H^{3/2}$ bound on $A_0(x,\psi,\nabla_{\pa F_0}\psi)$. Moreover, its $L^\infty$ norm is at most $C\sigma_0$, since $A_0(x,0,0)=0$ and $\|\psi\|_{C^1}\leq\sigma_0$. Interpolating between $L^2$ and $H^{3/2}$ by Proposition~\ref{prop:interpolation}, we obtain
\[
\|A_0(x,\psi,\nabla_{\pa F_0}\psi)\|_{H^{\frac54}}\leq C\|A_0(x,\psi,\nabla_{\pa F_0}\psi)\|_{H^{3/2}}^{5/6}\|A_0(x,\psi,\nabla_{\pa F_0}\psi)\|_{L^2}^{1/6} \leq C\sigma_0^{1/6}.
\]
Thus Lemma~\ref{lem:products}(iii), with $r=5/4$, implies
\[
\|\langle A_0(x,\psi,\nabla_{\pa F_0}\psi),\nabla^2_{\pa F_0}w\rangle\|_{H^{\frac12}} \leq C\|A_0(x,\psi,\nabla_{\pa F_0}\psi)\|_{H^{\frac54}}\|w\|_{H^{\frac52}} \leq C\sigma_0^{1/6}\|w\|_{H^{\frac52}}.
\]
For the remaining terms, set $\theta_\tau=\varphi+\tau w$. For $G=A_0,a_0$, by the fundamental theorem of calculus we have
\[
\begin{split}
&G(x,\psi,\nabla_{\pa F_0}\psi)-G(x,\varphi,\nabla_{\pa F_0}\varphi)\\
&\quad=\int_0^1\left[\pa_zG(x,\theta_\tau,\nabla_{\pa F_0}\theta_\tau)w+D_pG(x,\theta_\tau,\nabla_{\pa F_0}\theta_\tau)\nabla_{\pa F_0}w\right]d\tau.
\end{split}
\]
The coefficients in the integrand are uniformly bounded in $H^{3/2}$, since $\theta_\tau$ is uniformly bounded in $H^{5/2}$. Applying Lemma~\ref{lem:products}(iii) with $r=3/2$, we therefore get
\[
\|G(x,\psi,\nabla_{\pa F_0}\psi)-G(x,\varphi,\nabla_{\pa F_0}\varphi)\|_{H^{\frac12}}\leq C\|w\|_{H^{\frac32}}.
\]
This estimates the third term. For the second one we also use Lemma~\ref{lem:products}(iv) and the uniform $C^{2,\alpha}$ bound on $\varphi$, with $\alpha>1/2$:
\[
\|\langle A_0(x,\psi,\nabla_{\pa F_0}\psi)-A_0(x,\varphi,\nabla_{\pa F_0}\varphi),\nabla^2_{\pa F_0}\varphi\rangle\|_{H^{\frac12}}\leq C\|\varphi\|_{C^{2,\alpha}}\|w\|_{H^{\frac32}}\leq C\|w\|_{H^{\frac32}}.
\]
Combining these estimates, we obtain, for every $\eta>0$,
\[
\|R_\psi-R_\varphi\|_{H^{\frac12}}\leq C\sigma_0^{1/6}\|w\|_{H^{\frac52}}+C\|w\|_{H^{\frac32}}\leq(C\sigma_0^{1/6}+\eta)\|w\|_{H^{\frac52}}+C_\eta\|w\|_{H^1},
\]
where the last inequality follows from $\|w\|_{H^{3/2}}\leq C\|w\|_{H^1}^{2/3}\|w\|_{H^{5/2}}^{1/3}$  by Proposition~\ref{prop:interpolation}, and  by Young's inequality. Hence, we have \eqref{wsu6}.

We proceed by using \eqref{wsu2}, an elliptic estimate on $\pa F_0$, the trace theorem and \eqref{wsu6} to deduce 
\[
\begin{split}
\|w\|_{H^{\frac52}}&\leq C\bigl(\|\Delta_{\pa F_0}w\|_{H^{\frac12}}+\|w\|_{L^2}\bigr) \leq C\bigl( \|v\|_{H^{\frac12}} + \|R_\psi - R_\varphi\|_{H^{\frac12}} +\|w\|_{L^2}  \bigr)\\
&\leq C\|v\|_{H^1(\T^3)}+C(C\sigma_0^{1/6}+\eta)\|w\|_{H^{\frac52}}+C_\eta\|w\|_{H^1}.
\end{split}
\]
Choosing $\eta$ and $\sigma_0$ sufficiently small, we absorb the term in the  middle and obtain
\[
\|w\|_{H^{\frac52}}\leq C\|v\|_{H^1(\T^3)}+C\|w\|_{H^1}. 
\]
This together with \eqref{wsu6} implies 
\[
\|R_\psi-R_\varphi\|_{H^{1/2}} \leq(C\sigma_0^{1/6}+\eta)\|v\|_{H^1(\T^3)} +C_\eta\|w\|_{H^1}.   
\]
Therefore we obtain \eqref{wsu5} when $\sigma_0$ and $\eta$ are chosen small enough.

Let us now estimate the last term in \eqref{wsu3}. By \eqref{wsu5},  \eqref{simple2} and Young's inequality we have 
\[
\begin{split}
\left|\int_{\pa F_0}(R_\varphi-R_\psi)\pa_t w\,d\H^2\right|
&\leq \|R_\psi-R_\varphi\|_{H^{1/2}}\|\pa_t w\|_{H^{-1/2}}\\
&\leq C\bigl(\eps \|v\|_{H^1(\T^3)} + C_\eps\|w\|_{H^1}\bigr)\bigl(\D(t)^{1/2}+(1+\|\pa_t\varphi\|_{H^1})\|w\|_{H^1}\bigr)\\
&\leq  C \eps\|v\|_{H^1(\T^3)}^2 +C_\eps\bigl(1+\|\pa_t\varphi\|_{H^1}^2\bigr)\|w\|_{H^1}^2.
\end{split}
\]
Combining this with \eqref{wsu3} and \eqref{wsu4}, we get
\beq\label{eq:wsu-gradient}
\frac{d}{dt}\frac12\|\nabla_{\pa F_0}w\|_{L^2}^2\leq-\frac12\D(t) + C \eps \|v\|_{H^1(\T^3)}^2+C_\eps \bigl(1+\|\pa_t\varphi\|_{H^1}^2\bigr)\|w\|_{H^1}^2.
\eeq

We still need to control $\|v\|_{H^1(\T^3)}^2$ in terms of $\D(t) = \|\nabla v\|_{L^2(\T^3)}^2$. To that aim we  have  by Poincar\'e's inequality and the trace theorem that 
\[
\|v\|_{H^1(\T^3)}\leq C\left(\|\nabla v\|_{L^2(\T^3)}+\big|\int_{\pa F_0}v\,d\H^2\big|\right). 
\]
We integrate \eqref{wsu2}, use  $\int_{\pa F_0}\Delta_{\pa F_0}w\,d\H^2=0$ and \eqref{wsu5} and have
\[
\|v\|_{H^1(\T^3)}\leq C\D(t)^{\frac12}+C\eps \|v\|_{H^1(\T^3)} +C_\eps\|w\|_{H^1}.
\]
When $\eps>0$ is chosen small, we may absorb the term in the middle and have 
\[
\|v\|_{H^1(\T^3)}\leq C\D(t)^{\frac12}+C_\eps \|w\|_{H^1}.
\]
Therefore we may estimate  \eqref{eq:wsu-gradient} as
\beq\label{eq:wsu-10}
\frac{d}{dt}\frac12\|\nabla_{\pa F_0}w\|_{L^2}^2\leq-\frac14\D(t)+C\bigl(1+\|\pa_t\varphi\|_{H^1}^2\bigr)\|w\|_{H^1}^2
\eeq
when $\eps$ is chosen small enough.

Finally, using that $w\in H^1(0,T_0\land T_M;H^{-1/2}(\pa F_0))$ and \eqref{simple2}, we obtain that 
\[
\begin{split}
\frac{d}{dt}\frac12\|w\|_{L^{2}}^2
&\leq\|w\|_{H^{1/2}}\|\pa_t w\|_{H^{-1/2}}\\
&\leq C\|w\|_{H^1}\D(t)^{1/2}+C\bigl(1+\|\pa_t\varphi\|_{H^1}\bigr)\|w\|_{H^1}^2\\
&\leq\frac18\D(t)+C\bigl(1+\|\pa_t\varphi\|_{H^1}^2\bigr)\|w\|_{H^1}^2,
\end{split}
\]
where in the last line we used Young's inequality.
Adding this to \eqref{eq:wsu-10} yields
\[
\frac{d}{dt}\mathcal E(t)\leq C\bigl(1+\|\pa_t\varphi\|_{H^1}^2\bigr)\|w\|_{H^1}^2= 2 C\bigl(1+\|\pa_t\varphi\|_{H^1}^2\bigr)\mathcal E(t),
\]
which establishes  \eqref{eq:consistency-1}. By  Gr\"onwall's lemma  and by Lemma \ref{lem:akka-uno-classical} we infer $\mathcal E(t)=0$ for all $t \in [0,T_0\land T_M]$,  that is,  $\psi(\cdot,t)=\varphi(\cdot,t)$ for all $t\in[0,T_0\land T_M]$.
\end{proof}

\begin{remark}\label{datimobilibis}
The proof of Proposition~\ref{wsu} also applies when $\psi$ is obtained from discrete schemes with initial sets $E_0^{(h)}$ as in Remark~\ref{datimobili}, provided that the limiting initial set $E_0$ satisfies \eqref{eq:initial-reg-for-E-0}. Indeed, the argument uses only the regularity and the weak equation provided by Theorem~\ref{convergence}, together with the initial condition $\psi(\cdot,0)=\psi_{E_0}$.
\end{remark}

In the following, with a slight abuse of language we will say that a sequence of sets $G_h$  converges in $H^{\frac52}$ to a smooth set $G$ if $G_h$ converges to  $G$ in $L^1$, $\pa G_h=\{x+\psi_{G_h}(x)\nu_G(x):\,x\in\pa G\}$ and $\psi_{G_h}\to 0$ in $H^{\frac52}(\pa G)$.

\begin{proof}[\textbf{Proof of Theorem~\ref{consistency}}]
Proposition~\ref{wsu} implies that the flat flow $E_t$ coincides with the classical solution $F_t$ in some time interval $[0,T')$. We may assume $T'<T_0$, and by Theorem~\ref{convergence}, up to a subsequence, the discrete approximation $E_t^{(h)}$ converges to $F_t$ in $H^{5/2}$ for a.e. $t\in(0,T')$. Thus, fixing a sequence of time steps defining $E_t$, we may set
\[
\begin{aligned}
T^*=\sup\bigl\{T'\in(0,T):\;&E_t=F_t\text{ for all }t\in[0,T'),\\
&\text{and, along a subsequence, }E_t^{(h)}\to F_t
\text{ in }H^{5/2}\text{ for a.e. }t\in(0,T')\bigr\}.
\end{aligned}
\]
We claim that $T^*=T$, the maximal existence time of the classical flow.

Suppose by contradiction that $T^*<T$. The idea is now to apply Theorem~\ref{convergence} and Proposition~\ref{wsu} with $F_{T^*}$ in place of $F_0$. To this end, fix $\alpha'\in(1/2,1)$ and $M\geq1$ and, correspondingly, choose $\sigma_*>0$ smaller than the $C^1$ smallness thresholds in Theorem~\ref{convergence} and Proposition~\ref{wsu}, both applied with reference set $F_{T^*}$. Since $F_t$ is smooth near $T^*$, its height  functions $\psi_{F_s}$ over $\pa F_{T^*}$ satisfy $\psi_{F_s}\to0$ in $C^{2,\alpha'}(\pa F_{T^*})$ as $s\to T^*$ and thus, for $s$ sufficiently close to $T^*$, we have
\beq\label{buoniesse}
\|\psi_{F_s}\|_{C^{2,\alpha'}}\leq M,
\qquad
\|\psi_{F_s}\|_{C^1}\leq\frac{\sigma_*}{4}.
\eeq
Here and below all  the norms are taken on $\pa F_{T^*}$. If moreover $E_s^{(h)}\to F_s$ in $H^{5/2}$, then for $h$ small enough
\[
\|\psi_{E_s^{(h)}}\|_{C^1}\leq\frac{\sigma_*}{2},
\qquad
\|\psi_{E_s^{(h)}}\|_{H^{5/2}}\leq1+\|\psi_{F_s}\|_{H^{5/2}}\leq K,
\]
with $K$ independent of $s$.  By Theorem~\ref{convergence}, Proposition~\ref{wsu} and Remarks~\ref{datimobili}~and~\ref{datimobilibis}, we can therefore choose the same time $\widetilde T>0$ for all such starting times $s$. By decreasing $\widetilde T$, if necessary, we may ensure that  $T^*-\widetilde T>0$, $T^*+\widetilde T<T$, and that the bounds \eqref{buoniesse} hold for all $s\in(T^*-\widetilde T,T^*)$.
We now choose $T'$ in the set defining $T^*$ with $T'>T^*-\widetilde T/2$,  and $\eps\in(0,\widetilde T/2)$ such that, setting  $s:=T^*-\eps<T'$, $E_s^{(h)}\to F_s$ in $H^{5/2}$ along  a  nonrelabeled subsequence.  We now restart the discrete scheme from $E_s^{(h)}=E_{\lfloor s/h\rfloor}^{(h)}$. Theorem~\ref{convergence},  Proposition~\ref{wsu} and Remark~\ref{datimobilibis} imply  $E_t=F_t$ for $t\in[s,s+\widetilde T)$ and, after a further extraction,
\[
E_t^{(h)}\to F_t\quad\text{in }H^{5/2}
\quad\text{for a.e. }t\in(0,s+\widetilde T).
\]
 Since  $s+\widetilde T>T^*$, we have reached a contradiction.
\end{proof}

\section{Asymptotic regularity, proof of Theorem \ref{asymptotics}}

In the proof of Theorem~\ref{asymptotics} we fix $R\geq R_0(M)$ and work in $\T_R^3$, with $|E_0|=|B_r|=1$. The estimates and regularity results from Sections~3 and~4 apply on this torus with the same proofs; their constants may also depend on $R$.

The crucial advantage of Theorem \ref{convergence} is the low regularity assumption on  the initial set. Indeed, we are able to guarantee the $H^{\frac12}$-bound for the mean curvature for almost every time directly from the dissipation inequality \eqref{eq:dissip}. 
More challenging is to prove that the flow is $C^1$-close to a smooth reference set.  For this we use two results. The first is the convergence result from  \cite{JMOS}, which characterizes the possible limiting  sets when the torus is sufficiently large. 
\begin{proposition}[Theorem 1.3 in \cite{JMOS}]
\label{prop:JuMoOrSpa}
Fix $v,M>0$. There exists $R_0=R_0(v,M)\geq1$ with the following property. Let $(E_t)_{t\geq0}$ be a flat flow for \eqref{eq:mullins} in $\T_R^3$, $R\geq R_0$, starting from a set of finite perimeter $E_0$ with $|E_0|=v$ and $P_{\T_R^3}(E_0)\leq M$. Then there are $N\in\N$ and points $x_1(t),\dots,x_N(t)\in\T_R^3$ such that, setting $\rho=(3v/(4\pi N))^{1/3}$ and $G_t=\bigcup_{i=1}^N B_\rho(x_i(t))$, we have $|x_i(t)-x_j(t)|\geq2\rho$ for $i\neq j$ and
\[
|E_t\Delta G_t|\to0\qquad\text{as }t\to\infty.
\]
Assume in addition that there are $\delta>0$ and $T_0$ such that $|x_i(t)-x_j(t)|\geq2\rho+\delta$ for all $i\neq j$ and $t\geq T_0$. Then there are points $x_1,\dots,x_N\in\T_R^3$, with $|x_i-x_j|>2\rho$ for $i\neq j$, such that, writing $F=\bigcup_{i=1}^N B_\rho(x_i)$, we have
\[
|E_t\Delta F|+\big|P_{\T_R^3}(E_t)-4\pi N\rho^2\big|\leq Ce^{-t/C}
\]
for some $C>1$. In particular, the latter conclusion always holds if $N=1$.
\end{proposition}

Using Proposition \ref{prop:JuMoOrSpa}  we are able to show that the flow is asymptotically close to a ball in $L^1$. We use the dissipation inequality \eqref{eq:dissip} and the following result due to Sch\"atzle to upgrade the $L^1$ closeness to $C^1$ closeness.   
 \begin{proposition}[Theorem 1.3 in \cite{Sch}]
\label{propschatzle}
Assume $E \subset \T_R^3$ is a $C^2$-regular set  and $u \in H^1(\T_R^3)$ such that $u = H_E$ on $\partial E$. Assume $P_{\T_R^3}(E) + \|u\|_{H^1(\T_R^3)} \leq M$. Then it holds 
\[
\|H_E\|_{L^4(\pa E)} \leq C(M,R),
\]
for a constant $C$ depending on $M$ and $R$. 
\end{proposition}

\begin{proof}[\textbf{Proof of Theorem  \ref{asymptotics}}]
\smallskip

\textbf{Step 1.} \emph{$L^1$-convergence to a ball}:   By the assumption and by Proposition \ref{prop:JuMoOrSpa} there is a disjoint union of balls of equal radius $G_t =\bigcup_{i=1}^N B_\rho(x_i(t)) $, where the points $x_i(t)$ may depend on time, such that
 $\big|E_t \Delta G_t \big| \to 0$ as $t \to \infty$. By compactness we may find a sequence $t_k \to \infty$ and points $x_1, \dots, x_N$ with   $|x_i -x_j| \geq 2 \rho$ for $i \neq j$, where $\rho = \frac{r}{N^{1/3}}$,   such that for $G_\infty = \bigcup_{i=1}^N B_\rho(x_i)$ it holds 
\[
\big|E_{t_k} \Delta G_\infty \big| \to 0 \qquad \text{as} \,\, k \to \infty 
\]
and $\lim_{k \to \infty} P_{\T_R^3}(E_{t_k}) = \liminf_{t \to \infty} P_{\T_R^3}(E_t)$. Since $P_{\T_R^3}(G_\infty) = 4 \pi r^2 N^{\frac13}$, lower semicontinuity of the perimeter gives 
\[
\lim_{k \to \infty} P_{\T_R^3}(E_{t_k}) \geq P_{\T_R^3}(G_\infty) = 4 \pi r^2 N^{\frac13}.
\] 
The assumption $\liminf_{t \to \infty} P_{\T_R^3}(E_t) < 4 \pi  2^{\frac13}\, r^2 $ implies that $N=1$. Therefore the second statement of  Proposition \ref{prop:JuMoOrSpa} implies that the flow converges to one ball, i.e.,  
\begin{equation}
 \label{eq:asymp-1}
\big|E_t \Delta B_r(x_0) \big| \leq C e^{-\frac{t}{C}}.  
\end{equation}
We use normal graphs over $\partial B_r(x_0)$. 

\bigskip
\textbf{Step 2.}\, \emph{Upgrading the convergence}:  \, Next we use the estimate  \cite[inequality (6.24)]{JMOS} to deduce that for every $\eps>0$ there exists $T_\eps$ such that for all $t \in (T_\eps-1, T)$, where $T \geq 2T_\eps$ is arbitrary, it holds  
\[
\big| P_{\T_R^3}(E_t^{(h)}) - 4 \pi r^2 \big| \leq \eps 
\]
when $h$ is small. Then the dissipation inequality \eqref{eq:dissip} implies 
\beq\label{dissipa}
\frac12 \int_{T_\eps }^T \|\nabla U_t^{(h)}\|_{L^2(\T_R^3)}^2\, dt \leq 2 \eps. 
\eeq
We increase $T_\eps$ if necessary. Then \eqref{eq:asymp-1}  and uniform $L^1$ convergence on compact time intervals give $|E_t^{(h)}\Delta B_r(x_0)|\leq\eps$ for $t\in[T_\eps,T]$ and $h$ sufficiently small. Here uniform convergence follows from \cite[Lemma 6.1]{JMOS}.

Recall that by the Euler-Lagrange equation  \eqref{eq:Euler-Lagr2}  it holds $H_{E_t^{(h)}} = U_t^{(h)} +\lambda_t^{(h)}$ on $\pa E_t^{(h)}$. 
Since the volume is one and the initial perimeter is bounded by $M$, \cite[Lemma 6.2]{JMOS}  bounds the Lagrange multiplier in terms of $M$, $R$, and $ \| \nabla U_t^{(h)} \|_{L^2(\T_R^3)}$. Therefore we may find $t_{0, h} \in (T_\eps, T_\eps+1)$ such that $ \|U_{t_{0,h}}^{(h)}+\lambda_{t_{0,h}}^{(h)}\|_{H^1(\T_R^3)} \leq M_1$. Proposition \ref{propschatzle} implies that 
\[
\|H_{E_{t_{0, h}}^{(h)}}\|_{L^4(\pa E_{t_{0, h}}^{(h)})} \leq C(M_1, M).
\]
Since $\big|E_{t_{0, h}}^{(h)} \Delta B_r(x_0) \big| \leq \eps$ and $\big| P_{\T_R^3}(E_{t_{0,h}}^{(h)}) - 4 \pi r^2 \big| \leq \eps $, we may apply  the Allard regularity theory (see e.g. \cite{Sim}) to deduce that   $E_{t_{0, h}}^{(h)} $ is $C^{1,\alpha}$-close to the ball $B_r(x_0)$ for some $\alpha >0$, i.e., there is $\psi^{(h)}(\cdot, t_{0, h}) : \pa B_r(x_0) \to \R$ such that 
\[
\partial E_{t_{0, h}}^{(h)} = \{x + \psi^{(h)}(x,t_{0,h})\nu_{B_r(x_0)}(x) : x \in \partial B_r(x_0)  \}\qquad \text{with } \quad \|\psi^{(h)}(\cdot, t_{0, h}) \|_{C^{1,\alpha}(\pa B_r(x_0))} \leq C\omega(\eps),
\]
where  $\omega(\eps)\to 0$ as $\eps \to 0$. The trace theorem now gives a uniform $H^{1/2}$ bound for $H_{E_{t_{0,h}}^{(h)}}$. We may thus restart the discrete scheme at $t_{0,h}$ and apply Theorem~\ref{convergence} to conclude that we may parametrize the flow using height functions  $\psi^{(h)}(\cdot, t) : \pa B_r(x_0) \to \R$ for $t \in [t_{0,h},t_{0,h}+T_0]$. After extracting a subsequence with $t_{0,h}\to t_0$ and decreasing $T_0$ if necessary, Remark~\ref{datimobili} allows us to pass to the limit as $h\to0$ and write 
\[
\partial E_t = \{x + \psi(x,t)\nu_{B_r(x_0)}(x) : x \in \partial B_r(x_0)  \} \qquad \text{for all } \, t \in [t_0, t_0 + T_0]
\] 
and $\psi  \in H^1(t_0,t_0+T_0;H^1(\pa B_r(x_0))) \cap L^\infty(t_0,t_0+T_0;H^{\frac52}(\pa B_r(x_0)))$ with $\|\psi(\cdot, t) \|_{C^1(\pa B_r(x_0))} \leq \sigma_0$ for all $ t \in [t_0, t_0 + T_0]$. 

We recall that the estimate \eqref{convergence3}  implies 
\[
\int_{t_0}^{t_0+T_0} \|\pa_t \psi(\cdot,t)\|_{H^1(\pa B_r(x_0))}^2\, dt  \leq C = C(M_1,T_0) 
\] 
Thus, recalling also \eqref{dissipa}, we may choose a time $t_1 \in (t_0, t_0 + T_0)$ such that $\|\pa_t \psi(\cdot,t_1)\|_{H^1(\pa B_r(x_0))}^2 \leq \frac{C}{T_0}$ and $\|\nabla U_{t_1}\|_{L^2(\T_R^3)}^2 \leq  \frac{C\eps}{T_0}$. 
 We also choose $t_1$ among the times of strong $H^{5/2}$ convergence in Theorem~\ref{convergence}. By \eqref{convergence0.5} the associated potential $U_{t_1}$ is a solution of the equation 
\[
-\Delta U_{t_1} =  g\,\mathcal{H}^2\lfloor \partial E_{t_1} \qquad\text{in } \T_R^3,  
\]
where for a.e.  $x \in \partial B_r(x_0)$ it holds  $g(x + \psi(x,t_1)\nu_{B_r(x_0)}(x) ) = \pa_t\psi(x,t_1) b(x,\psi, \nabla_{\pa B_r(x_0)} \psi)$ for a smooth function $b(x,\cdot, \cdot)$. Since $\|\psi(\cdot,t_1)\|_{H^{\frac52}}\leq C$ and $\|\pa_t\psi(\cdot,t_1)\|_{H^1}\leq C$, we have $\|g\|_{H^1(\pa E_{t_1})}\leq C$. We apply Lemma~\ref{lem:Prop3.6}(ii) to $U_{t_1}$ minus its average on $\T_R^3$. Since $U_{t_1}=H_{E_{t_1}}$ on $\pa E_{t_1}$, we obtain
$[H_{E_{t_1}}]_{C^{\alpha'}(\pa E_{t_1})}\leq C\|g\|_{H^1(\pa E_{t_1})}$ for every $\alpha'\in(0,1)$. Thus, taking into account also the uniform $L^4$ bound for $H_{E_{t_1}}$ (which comes from the $H^{5/2}$-bound on the height function), we have
\begin{equation}
\label{eq:asymp-2}
\|H_{E_{t_1}}\|_{C^{\alpha'}(\pa E_{t_1})}\leq C\bigl(1+\|g\|_{H^1(\pa E_{t_1})}\bigr)\leq C.
\end{equation}
By elliptic regularity for the mean curvature equation, we conclude that $\|\psi(\cdot,t_1)\|_{C^{2,\alpha'}(\pa B_r(x_0))}\leq C$.

\bigskip
\textbf{Step 3.}\, \emph{Conclusion}:  \, We have thus obtained $t_1$  such that $E_{t_1}$ is $C^{2,\alpha'}$-regular  and is $C^1$-close to $B_r(x_0)$, with $\alpha'\in(\tfrac12,1)$.  We note that by \eqref{eq:asymp-2} the $C^{2,\alpha'}$-bound is uniform. Equation  \eqref{eq:asymp-1}   and interpolation give an exponentially small $C^1$ bound.  We may therefore  conclude by Theorem~\ref{consistency} and Remarks~\ref{datimobili} and~\ref{datimobilibis} that the classical solution $F_t$ starting from $E_{t_1}$ agrees with the flat flow as long as it exists. On the other hand, since the set $E_{t_1}$ is close to the ball, and the potential satisfies $\|\nabla U_{t_1}\|_{L^2(\T_R^3)}^2 \leq  \frac{C\eps}{T_0}$,  we may use the result  \cite[Theorem 3.4] {AFJM} to deduce that the classical solution exists for all times and converges to a ball in $H^{\frac52}$. Obviously, this ball has to be $B_r(x_0)$. Therefore we conclude that the flat flow does not develop singularities. For all $t\geq t_1$, the flat flow is smooth and can be parametrized as follows
\[
\partial E_t = \{x + \psi(x,t)\nu_{B_r(x_0)}(x) : x \in \partial B_r(x_0)  \}\qquad \text{with } \quad \|\psi(\cdot, t) \|_{H^{\frac52}(\pa B_r(x_0))} \leq C e^{-\frac{t}{C}}. 
\]
 By \cite{ES1} and parabolic smoothing along the stable classical flow, the height functions have uniform bounds in every $C^m$ norm for $t\geq t_1+1$. Therefore the estimate $ \|\psi(\cdot, t) \|_{C^k(\pa B_r(x_0))} \leq C_k e^{-\frac{t}{C_k}}$ for $t \geq t_1 +1$ follows from interpolation. 
 \end{proof}

\begin{remark}\label{palledisgiunte}
We conclude by observing that Theorem~\ref{asymptotics} extends to the case of several well-separated limiting balls. Under the hypotheses of Proposition~\ref{prop:JuMoOrSpa}, assume that its separation condition holds and let $F$ be the limiting union of balls given by that proposition. Then there exists $T>0$ such that the flat flow defines a smooth classical solution to the Mullins-Sekerka flow in $[T,\infty)$ and converges exponentially fast to $F$ in every $C^k$ norm. More precisely, for all $t\geq T$ we may write
\[
\pa E_t=\{x+\psi(x,t)\nu_F(x):x\in\pa F\},\qquad \|\psi(\cdot,t)\|_{C^k(\pa F)}\leq C_k e^{-c_k t},
\]
for every integer $k\geq0$, with constants $C_k,c_k>0$.

Indeed, by Proposition~\ref{prop:JuMoOrSpa} the sets converge exponentially to $F$ in $L^1$ and their perimeters converge exponentially to $P_{\T_R^3}(F)$. Step 2 of the proof of Theorem~\ref{asymptotics} applies with $F$ in place of the ball and yields arbitrarily large times $t_1$ at which the height functions have a uniform $C^{2,\alpha'}$ bound and tend to zero in $C^1$, hence also in $C^{2,\alpha}$ for $\tfrac12<\alpha<\alpha'$. The stability result used in Step 3 does not apply to $F$ when $N>1$, since the multi-bubble configuration is not stable.  However, we can use a continuation argument exploiting the fact that  the flat flow stays close to $F$ in $L^1$ at all large times. For initial normal graphs in a fixed small $C^{2,\alpha}$ neighbourhood of $F$, the local theory in \cite{ES1} gives a common existence time $\tau>0$ and uniform higher derivative bounds on $[\tau/2,\tau]$. By Theorem~\ref{consistency} and Remarks~\ref{datimobili} and~\ref{datimobilibis}, the classical solution starting at $t_1$ agrees with the flat flow. Thus at $s=t_1+\tau/2$ its height function has a uniform $C^3$ bound, while in normal coordinates
\[
\|\psi(\cdot,s)\|_{L^1(\pa F)}\leq C|E_s\Delta F|\leq Ce^{-cs}.
\]
By interpolation the height function $\psi(\cdot,s)$ is small in $C^{2,\alpha}$, so we can start again in the same $C^{2,\alpha}$ neighbourhood. Since $\tau$ and the smoothing bounds are uniform and the $L^1$ estimate holds for all later times,  we can  iterate  this argument infinitely many times at intervals of length $\tau/2$. This yields  a classical solution for all later times, and by interpolation with the higher derivative bounds we infer  exponential convergence in every $C^k$ norm.
\end{remark}

\section*{Acknowledgements} VJ was partially  supported by the Academy of Finland grant 347550.  The work of MM  has been partially supported by PRIN 2022 Project “\textit{Geometric Evolution Problems and Shape Optimization (GEPSO)}”, PNRR Italia Domani, financed by European Union via the Program NextGenerationEU, CUP D53D23005820006.  MM is a  member of Gruppo Nazionale per l’Analisi Matematica, la Probabilità e le loro Applicazioni (GNAMPA), which is part of the Istituto Nazionale di Alta Matematica (INdAM).

\end{document}